\documentclass[a4paper, 11pt]{article}
\usepackage{float}
\usepackage[T1]{fontenc}
\usepackage[utf8]{inputenc}
\usepackage[english]{babel}

\usepackage{geometry}
\usepackage{graphicx}
\usepackage{amsfonts}
\usepackage{amsmath}
\usepackage{amsthm}
\usepackage{amssymb}
\usepackage{enumerate}
\usepackage{mathtools}
\usepackage[noadjust]{cite}
\usepackage{centernot}
\usepackage{indentfirst}
\usepackage{hyperref}
\usepackage{afterpage}
\usepackage{pdflscape}

\usepackage{enumitem}
\setlist[enumerate]{font=\upshape,label=(\arabic*)}
\setlist{itemsep=1pt,topsep=4pt}

\usepackage{rotating}

\newtheorem{theorem}{Theorem}[section]

\newtheorem{proposition}[theorem]{Proposition}
\newtheorem{lemma}[theorem]{Lemma}
\theoremstyle{definition}
\newtheorem{definition}[theorem]{Definition}
\newtheorem{notation}[theorem]{Notation}
\newtheorem{example}[theorem]{Example}
\newtheorem{remark}[theorem]{Remark}

\numberwithin{equation}{section}

\def\A{\mathcal{A}}

\def\R{\mathbb{R}}

\def\F{\mathbb{F}}
\def\Okubo{\mathcal{O}}

\def\t{{\rm t}}
\def\n{{\rm n}}
\DeclareMathOperator{\s}{s}
\DeclareMathOperator{\tr}{tr}
\DeclareMathOperator{\spn}{span}
\DeclareMathOperator{\D}{d}
\DeclareMathOperator{\diam}{diam}
\DeclareMathOperator{\dis}{dis}
\DeclareMathOperator{\algop}{alg}
\DeclareMathOperator{\Aut}{Aut}
\DeclareMathOperator{\chrs}{char}

\newcommand\scpr[2]{\n ( #1, #2 )}
\newcommand\alg[1]{\algop \langle #1 \rangle}

\newcommand{\frsl}{{\mathfrak{sl}}}
\newcommand{\id}{\mathrm{id}}

\title{Commuting graphs of finite-dimensional flexible composition algebras}

\author{
Svetlana Zhilina$^{a,b}$ and Danil Pavlinov$^{a,b}$
}
\date{\small \em
$^a$Lomonosov Moscow State University, Moscow, 119991, Russia\\
$^b$Moscow Center of Fundamental and Applied Mathematics, Moscow, 119991, Russia
}

\providecommand{\keywords}[1]{\textbf{Keywords:} #1}\providecommand{\msc}[1]{\textbf{MSC 2020:} #1}

\newcommand\freefootnote[1]{%
    \bgroup
    \renewcommand\thefootnote{\fnsymbol{footnote}}%
    \renewcommand\thempfootnote{\fnsymbol{mpfootnote}}%
    \footnotetext[0]{#1}%
    \egroup
}

\begin{document}
\maketitle

\begin{abstract}
Commuting graphs of finite-dimensional flexible composition algebras over an arbitrary field~$\F$ are considered: their connected components are described, and their diameters are computed. Such algebras are either Hurwitz or symmetric composition algebras, and the latter consist of Okubo algebras and forms of para-Hurwitz algebras.

The most interesting and difficult case is provided by Okubo algebras, where the main result relies upon two key statements. First, it is shown that, given an arbitrary nonzero element~$x$, at least one of the following two possibilities holds: its centralizer either coincides with the two-dimensional subalgebra $\alg{x}$ generated by~$x$, or contains an element~$y$ such that $\alg{y}$ is one-dimensional. Second, it is proved that if each of the two elements generates a one-dimensional subalgebra, then their centralizers have nonzero intersection.
\end{abstract}


\msc{05C25, 17A20, 17A75.}

\freefootnote{This work was supported by the Ministry of Science and Higher Education of the Russian Federation as part of the program of the Moscow Center of Fundamental and Applied Mathematics under agreement No. 075-15-2025-345.}

\freefootnote{Email addresses: \texttt{s.a.zhilina@gmail.com} (Svetlana Zhilina), \texttt{pavlinov.d.aa@gmail.com} (Danil Pavlinov)}

\section{Introduction}

{\em Relation graphs} provide a convenient tool for visualizing and studying binary relations on algebraic structures. The vertices of such a graph are the elements of the structure or their equivalence classes, and the edges correspond to the pairs satisfying the relation under consideration. For an arbitrary (possibly non-unital, noncommutative, or non-associative) algebra $\A$ over a field $\F$, of greatest interest are the commuting, zero divisor, and orthogonality graphs.

In the current paper we focus on the study of commuting graphs. Their definition is closely related to the notion of the commutative center. The {\em commutative center} of an algebra $\A$ is the set of those elements in~$\A$ that commute with all elements:
\[
    C_\A = \big\{ c \in \A \mid cb=bc \quad \forall \, b \in \A \big\}.
\]

\begin{notation}
    For any subset $X$ of a linear space $V$ over~$\F$, the set of one-dimensional subspaces spanned by nonzero elements of~$X$ is denoted by
    \[
        \mathbb{P}(X) = \{ \mathbb{F} x \mid x \in X \setminus \{ 0 \} \}.
    \]
\end{notation}

\begin{definition} \label{definition:graphs}
    The {\em commuting graph} $\Gamma_C(\A)$ of an algebra $\A$ over a field~$\F$ is the graph whose vertices correspond to the elements of the set
    \[
    \mathbb{P}(\A/C_\A) = \{ [a] = \mathbb{F}a + C_{\A} \mid a \in \A \setminus C_\A \},
    \]
    and two distinct vertices $[a]$ and $[b]$ are adjacent if and only if $ab = ba$.
\end{definition}

Recall that, in a graph $\Gamma$, $\D(u,v)$ denotes the {\em distance} between two vertices $u$ and $v$, and $\diam(\Gamma) = \sup\limits_{u,v \in \Gamma} \D(u,v)$ is the {\em diameter} of $\Gamma$.

The aim of the current paper is a systematic study of the commuting graphs of finite-dimensional flexible composition algebras, in particular, the description of their connected components and the computation of their diameters. Elduque and Myung showed~\cite[Theorem~3.2]{EM04} that any finite-dimensional flexible composition algebra is either unital (i.e., it is a Hurwitz algebra) or symmetric. By a classical result of Jacobson~\cite{Jacobson}, the dimension of a finite-dimensional composition algebra is $1$, $2$, $4$, or~$8$. It is widely known (see, for example, \cite[(33.17)]{KMRT98} and \cite[Theorem~2.5]{Eld21}) that the Hurwitz algebras over~$\F$ of the corresponding dimensions are the field~$\F$ itself, quadratic étale algebras over~$\F$, generalized quaternion and octonion algebras. Moreover, by~\cite[Theorem~2.9]{Eld18}, the class of symmetric composition algebras consists precisely of Okubo algebras and forms of para-Hurwitz algebras, the latter being obtained from Hurwitz algebras by modifying the multiplication.

Relation graphs of composition algebras have been considered before. For instance, the commuting, zero divisor, and orthogonality graphs of split Hurwitz algebras over the field of real numbers have been studied in~\cite{our_split-algebras}. In the case of dimension~$8$ their description relies on the octonionic analogue of the real Jordan normal form~\cite[Corollary~5.23]{our_split-algebras}. Its proof uses the isomorphism between the split octonions and the Zorn vector-matrix algebra, which is valid over any ground field~$\F$, see~\cite[p.~46, Chapter~2, Theorem~7]{Zhevlakov}. A similar but considerably stronger result was obtained by Lopatin and Zubkov~\cite{Lopatin-Zubkov} for the split octonions over an arbitrary algebraically closed field: they classified the orbits of the action of the automorphism group on the set of pairs of octonions by providing a minimal set of representatives of these orbits. Since commutativity is a relation invariant under automorphisms, such a classification also yields a description of the commuting graph.

The current paper continues the study of relation graphs of Okubo algebras initiated in~\cite{Zhilina-Pavlinov, Zhilina-Pavlinov-ortho}. It was shown in~\cite[Proposition~3.2]{Zhilina-Pavlinov} that the commuting graph of the pseudo-octonion algebra $P_8(\F)$ (i.e., the split Okubo algebra) over a field~$\F$, $\chrs \F \neq 3$, which contains a primitive cube root of unity, is isomorphic to the commuting graph of the matrix algebra $M_3(\F)$. Hence it follows from~\cite[Theorem~19]{Akbari} that if $\Gamma_C(P_8(\F))$ is connected, then its diameter equals~$4$. In particular, if the field~$\F$ is algebraically closed, then $P_8(\F)$ is the unique Okubo algebra over~$\F$ up to isomorphism, $\Gamma_C(P_8(\F))$ is connected, and its diameter equals~$4$. Moreover, by~\cite[Theorem~5.11]{Zhilina-Pavlinov}, the commuting graph of the real division Okubo algebra is also connected, and its diameter equals~$4$ as well. The proof of this statement relies on~\cite[Corollary~4.6]{Zhilina-Pavlinov}, which shows that the distance between any two idempotents in the commuting graph of an arbitrary Okubo algebra is at most two, that is, the intersection of their centralizers is nonzero.

In~\cite[Theorem~3.15]{Zhilina-Pavlinov-ortho} the connected components of the orthogonality graph of an arbitrary Okubo algebra with isotropic norm were completely described. The number of connected components, their structure, and the values of their diameters may vary depending on the numerical characteristics of the ground field and of the algebra itself. A special role is played by the vertices corresponding to those zero divisors $x$ that satisfy $\n(x,x*x) = 0$; by~\cite[(34.10)]{KMRT98}, they can exist only in Okubo algebras with nonzero idempotents. In \cite[Section~4]{Zhilina-Pavlinov-ortho} it was also shown that the orthogonality graph of an Okubo algebra is always either geodetic or bigeodetic, that is, there are at most two shortest paths between any pair of vertices.

The main results of the current paper are Theorems~\ref{theorem:main-Okubo} and~\ref{theorem:main-hurwitz}, which describe the connected components of the commuting graphs of flexible composition algebras of dimension $8$: namely, generalized octonion algebras and the corresponding para-Hurwitz algebras, as well as Okubo algebras. Of independent interest is the auxiliary Theorem~\ref{theorem:quasi-idempotents-distance-two}, which strengthens the above-mentioned result on the distances between idempotents in the commuting graph of an arbitrary Okubo algebra. It states that the intersection of the centralizers of any two elements, each of which generates a one-dimensional subalgebra, always contains an element that also generates a one-dimensional subalgebra.

The paper is organized as follows. Section~\ref{section:notaion} contains the necessary facts about Hurwitz and symmetric composition algebras: their definitions and various constructions are given, the main properties are listed, and the precise statements of the classification theorems mentioned in the introduction are provided. This section also contains explicit multiplication tables for Okubo algebras with nonzero idempotents, see Tables~\ref{table:okubo-algebra-isotropic} and~\ref{table:okubo-algebra-idempotents}.

Section~\ref{section:two-dim-comp-subalgebras} is devoted to a detailed study of the properties of a nonzero element $x$ in an arbitrary symmetric composition algebra $(\mathcal S, *, \n)$ depending on the dimension of the subalgebra $\alg{x} = \spn \{ x, x*x\}$ generated by it. The set of those $x$ such that $\alg{x}$ is one-dimensional is denoted by $\mathcal{E}$. It can be easily seen that if $x \in \mathcal{E}$, then either $x$ is proportional to a nonzero idempotent, or $x*x = 0$. By Lemma~\ref{lemma:two-dim-comp-subalgebra-without-idempotents}, the subalgebra $\alg{x}$ contains no elements of the set $\mathcal{E}$ if and only if the polynomial
\[
    \chi_x(t) = t^3 - 3 \n(x) t - \scpr{x}{x*x} \in \F[t]
\]
is irreducible over~$\F$. By Lemma~\ref{lemma:irreducible-characteristic-polynomial-properties}, in this case $\alg{x}$ turns out to be a two-dimensional composition subalgebra, and Proposition~\ref{proposition:centralizer-algx} provides the explicit form of the centralizer for the elements with this property.

Note that the polynomial $\chi_x$ has already appeared in the literature on symmetric composition algebras. If $\chrs \F \neq 3$ and $\F$ contains a primitive cube root of unity, then every symmetric composition algebra of dimension at least two is of the form $(\mathcal A_0, *, \n)$, where $\mathcal A$ is a separable alternative algebra of degree~$3$, and $\mathcal A_0$ is the subspace of its traceless elements. This construction was obtained by Faulkner~\cite{Fau88} and formed the basis of the classification of symmetric composition algebras in~\cite{EM93}, see also~\cite[\S 34.C]{KMRT98}. Under this description, $\chi_x$ is exactly the generic characteristic polynomial of the element $x \in \mathcal A_0$. For the pseudo-octonion algebra $P_8(\F)$ it coincides with the usual characteristic polynomial of the matrix $x \in \frsl_3(\F)$, whereas for para-Hurwitz algebras it is always reducible, see Remark~\ref{remark:irreducible-ch-for-para-Hurwitz}.

In Section~\ref{section:path-of-len-2-between-quasi-idempotents} we refine the statement on the shortest path between nonzero idempotents in the commuting graph of an Okubo algebra which was obtained in~\cite{Zhilina-Pavlinov}. By Proposition~\ref{proposition:middle-element}, any two idempotents either commute or are connected by path of length two whose intermediate vertex corresponds to an element of~$\mathcal E$.
In Lemmas~\ref{lemma:length-two-path-quasi-idempotents} and~\ref{lemma:middle-element-quasi-idempotents} we extend this result to an arbitrary pair of elements of the set $\mathcal E$ in a symmetric composition algebra $\mathcal{S}$.
Combining these statements, we obtain Theorem~\ref{theorem:quasi-idempotents-distance-two} on the commuting graph of an arbitrary Okubo algebra: the distance between any pair of vertices corresponding to elements of $\mathcal E$ is at most two, and there is a vertex connecting them which again corresponds to an element of~$\mathcal E$.
For a non-split Okubo algebra with nonzero idempotents over a field of characteristic~$3$, the set $\mathcal E \cup \{ 0 \}$ turns out to be a three-dimensional commutative subalgebra, so the corresponding vertices are adjacent, see Proposition~\ref{proposition:quasi-idempotents-is-comm-subalgebra}.

In Section~\ref{section:commuting-graph} we describe the connected components of the commuting graph $\Gamma_C(\Okubo)$ of an Okubo algebra $\Okubo$ over an arbitrary field~$\F$ and compute their diameters.
By Theorem~\ref{theorem:main-Okubo}, the graph $\Gamma_C(\Okubo)$ has the following structure. If for some $x \in \Okubo$ the polynomial $\chi_x$ is irreducible over~$\F$, then the vertices corresponding to the elements of the subalgebra $\alg{x}$ form a connected component which is a clique. If $\Okubo$ contains no nonzero idempotents, then all vertices are of this form, and there are no other vertices. Otherwise all the remaining vertices belong to the same connected component, whose diameter equals~$3$ if $\chrs \F = 3$ and the algebra~$\Okubo$ is not split, and~$4$ in all other cases. In Examples~\ref{example:path-of-length-4} and~\ref{example:path-of-length-4-charF-3} we construct pairs of vertices such that the distance between them is the largest possible, using the explicit multiplication tables of Okubo algebras with nonzero idempotents. In Remark~\ref{remark:connectivity} we study the question whether the clique components exist or, equivalently, whether the graph $\Gamma_C(\Okubo)$ is disconnected, depending on the numerical characteristics of the field $\F$ and of the algebra $\Okubo$ itself.

In Section~\ref{section:Hurwitz-graphs} we consider the remaining finite-dimensional flexible composition algebras. In the case of dimension at most two these algebras are commutative, so their commuting graphs have no vertices. In dimensions $4$ and $8$ such algebras are either Hurwitz or para-Hurwitz, and the commuting graphs of a Hurwitz algebra~$\mathcal C$ and of the corresponding para-Hurwitz algebra coincide, see Remark~\ref{remark:comm-graphs-of-Hurwitz-and-para-Hurwitz}. If $\dim \mathcal C = 4$, then, by Proposition~\ref{proposition:main-four-dim}, the graph $\Gamma_C(\mathcal{C})$ has no edges. The case $\dim \mathcal C = 8$ relies on two known results. First, Lemma~\ref{lemma:centralizer-in-Hurwitz-algebra} provides the explicit form of the centralizer of an arbitrary element, using the description by Knarr and Stroppel~\cite{Knarr-Stroppel-25} as a basis. Second, Lemma~\ref{lemma:dist-between-degenerate-elem} and Proposition~\ref{proposition:equal-distance} completely determine the possible values of the distance between the vertices corresponding to elements~$x$ with $x \cdot x = 0$, based on the results on distances in orthogonality graphs of symmetric composition algebras, which were obtained in~\cite{Zhilina-Pavlinov-ortho}. By Theorem~\ref{theorem:main-hurwitz}, for $\dim \mathcal C = 8$ the graph $\Gamma_C(\mathcal{C})$ is disconnected: the vertices $[x]$ with $\dis(x) = \t(x)^2 - 4 \n(x) \neq 0$ are isolated. If $\chrs \F \neq 2$ and $\mathcal{C}$ is not split, then there are no other vertices. Otherwise all the remaining vertices form a connected component whose diameter equals~$3$ if $\chrs \F \neq 2$, and~$2$ if $\chrs \F = 2$.

\section{Definitions and known results}
\label{section:notaion}

\subsection{Composition and Hurwitz algebras}

For a quadratic form $q: V \to \F$ on a linear space~$V$ we define the associated symmetric bilinear form
\[
    q(u,v) = q(u + v) - q(u) - q(v)
\]
and the subspace
\[
V^{\perp} = \{ u \in V \mid q(u,v) = 0 \quad \forall \, v \in V \}.
\]
Following~\cite[p.~xix]{KMRT98}, we call the form $q$ {\em nonsingular} if either $V^{\perp} = \{ 0 \}$, that is, $q(u, v)$ is nondegenerate, or $\dim V^{\perp} = 1$ and $q(V^{\perp}) \neq 0$. The second case is possible only if $\chrs \F = 2$ and the dimension of~$V$ is either odd or infinite.

\begin{definition}
    Let $(\A, +, *)$ be an arbitrary algebra over a field~$\F$, possibly non-unital and non-associative, which is equipped with a nonsingular quadratic form $\n(\cdot)$. We say that the form $\n(\cdot)$ is {\em multiplicative} if $\n(a*b) = \n(a)\n(b)$ for all $a,b \in \A$. In this case $\A$ is called a {\em composition} algebra, and $\n(\cdot)$ is called the {\em norm}.
\end{definition}

\begin{remark}
    In the earlier literature on composition algebras, the nonsingularity condition was replaced by the strict nondegeneracy of the quadratic form $\n(\cdot)$, that is, the nondegeneracy of the associated symmetric bilinear form $\scpr{\cdot}{\cdot}$. Thus, the class of composition algebras over fields with $\chrs \F = 2$ was slightly narrowed. In the case of finite-dimensional algebras, the only difference lies in the convention of whether the field~$\F$ itself is considered to be a composition algebra: if $\chrs \F = 2$, then the norm $\n(a) = a^2$ is nonsingular but not strictly nondegenerate.
    
    A careful transfer of the proofs of the main statements on composition algebras to the case of a nonsingular norm was carried out in~\cite{KMRT98} and~\cite{Eld21}; however, in the former only the finite-dimensional case was considered.
\end{remark}

Every finite-dimensional composition algebra has dimension $1$, $2$, $4$, or $8$, see~\cite{Jacobson}. According to the following well-known criterion, the existence of zero divisors in an arbitrary finite-dimensional composition algebra~$\A$ is equivalent to the norm on~$\A$ being isotropic.
	
\begin{proposition}[{\cite[Lemma~2.1]{EM91}}] \label{proposition:norm-of-zero-divisor}
    Let $\A$ be a finite-dimensional composition algebra. A nonzero element $a \in \A$ is a left (right) zero divisor if and only if $\n(a) = 0$.
\end{proposition}
    
Unital composition algebras are called \emph{Hurwitz} algebras. Let us recall the main identities satisfied by a Hurwitz algebra $(\mathcal C, \cdot, \n)$ with unity~$1$, see~\cite[pp.~25--27, Chapter~2, Lemmas~1 and~2]{Zhevlakov}. For each $x \in \mathcal{C}$ we define its {\em trace} as $\t(x) = \scpr{x}{1}$. Then the formula $\overline{x} = \t(x)1-x$ defines an involution on $\mathcal{C}$, and for all $x \in \mathcal{C}$ we have $x \cdot \overline{x} = \overline{x} \cdot x = \n(x)1$, which is equivalent to the equality
\begin{equation}
\label{equation:ch}
    x \cdot x - \t(x) x + \n(x)1 = 0.
\end{equation}

\begin{notation} \label{notation:discriminant}
    For $x \in \mathcal C$ we set $\dis(x) = \t(x)^2 - 4 \n(x)$.
\end{notation}

The value $\dis(x)$ is the discriminant of the polynomial $X^2 - \t(x) X + \n(x)$. If $x \in \mathcal C \setminus \F 1$, then this polynomial is the minimal polynomial of $x$, and its discriminant coincides, up to sign, with the determinant of the matrix of the bilinear form $\scpr{\cdot}{\cdot}$ on the subalgebra $\F 1 \oplus \F x$. In particular, the condition $\dis(x) \neq 0$ is equivalent to the restriction of the norm to $\F 1 \oplus \F x$ being nonsingular.

The following classification of Hurwitz algebras over an arbitrary field is well known.

\begin{theorem}[{\cite[p.~32, Chapter~2, Theorem~1]{Zhevlakov}, \cite[(33.17)]{KMRT98}, \cite[Theorem~2.5]{Eld21}}] \label{theorem:classification}
Any Hurwitz algebra~$\mathcal{C}$ over a field~$\F$ is isomorphic to one of the following algebras:
\begin{enumerate}
    \item The field~$\F$ with the identity involution $\overline{x} = x$.
    \item A quadratic étale algebra $K(\mu) = \F + \F \ell_1$, where \[
    \ell_1^2 = \ell_1 + \mu, \qquad 4 \mu + 1 \neq 0,
    \]
    with the involution
    \[
    \overline{x + y \ell_1} = (x + y) - y \ell_1.
    \]
    If $\chrs \F \neq 2$, then $K(\mu)$ is isomorphic to the algebra $(\F,\alpha)$  obtained from~$\F$ by the Cayley--Dickson doubling process with the parameter $\alpha = (4\mu + 1)/4 \neq 0$.
    \item A generalized quaternion algebra $Q(\mu, \beta) = (K(\mu), \beta) = K(\mu) + K(\mu) \ell_2$  obtained from $K(\mu)$ by the Cayley--Dickson process with the parameter $\beta \neq 0$.
    \item A generalized octonion algebra $C(\mu, \beta, \gamma) = (Q(\mu, \beta), \gamma) = Q(\mu, \beta) + Q(\mu, \beta) \ell_4$ obtained from $Q(\mu, \beta)$ by the Cayley--Dickson process with the parameter $\gamma \neq 0$.
\end{enumerate}
\end{theorem}

\begin{example} \label{example:Zorn-algebra}
    The {\em Zorn vector-matrix algebra} is the composition algebra consisting of all $2 \times 2$ matrices of the form
    \begin{equation} \label{equation:vector-matrix-element}
    x = \begin{pmatrix}
    a&u\\
    v&b\\
    \end{pmatrix},
    \end{equation}
   where $a, b \in \F$ and $u, v \in \F^3$, with $\n(x) = ab - (u \, | \, v)$ and
    \[
    \begin{pmatrix}
    a&u\\
    v&b\\
    \end{pmatrix}
    \begin{pmatrix}
    a'&u'\\
    v'&b'\\
    \end{pmatrix}
    =
    \begin{pmatrix}
    a a' + (u \, | \, v') & a u' + b' u - v \times v'\\
    a' v + b v' + u \times u' & b b' + (v \, | \, u')\\
    \end{pmatrix},
    \]
    where $(\cdot \, | \, \cdot)$ and $\times$ denote the scalar and vector products of elements in $\F^3$, respectively. The Zorn algebra is the unique, up to isomorphism, split Hurwitz algebra of dimension~$8$, that is, a Hurwitz algebra with isotropic norm~\cite[p.~46, Chapter~2, Theorem~7]{Zhevlakov}. Its multiplication table attains an especially simple block form if we choose the so-called canonical basis of the Zorn algebra, which was described in~\cite[pp.~1040--1041]{Eld18}.

    For each $x$ from Eq.~\eqref{equation:vector-matrix-element} we have $\n(1,x) = \tr(x) = a+b$, and then
    \[
    \overline{x} = \begin{pmatrix}
    b&-u\\
    -v&a\\
    \end{pmatrix},
    \]
    that is, we obtain the ``adjugate matrix'' of $x$. The polynomial $X^2 - \t(x) X + \n(x)$ has the same form as the standard characteristic polynomial of $2 \times 2$ matrices, with the only difference that $\n(x)$ is a ``determinant'' with one of the two multiplications being replaced by the scalar product of vectors. Moreover, the element $x$ is a zero divisor if and only if its ``determinant'' $\n(x)$ is zero.
\end{example}

\subsection{Symmetric composition algebras}

\begin{definition} \label{definition:symmetric-composition}
    A composition algebra $(\A, *, \n)$ is called {\em symmetric} if for all $x, y, z \in \A$ we have
    \[ 
        \scpr{x*y}{z} = \scpr{x}{y*z}.
    \]
\end{definition}

\begin{theorem}[{\cite[Theorem 1]{Oku78D}}, {\cite[Theorem~3.2]{Eld21}}] \label{theorem:symmetric-flexible}
     A composition algebra $(\A, *, \n)$ is symmetric if and only if for all $x, y \in \A$ it holds that
    \begin{equation} \label{equation:symmetric}
        (x*y)*x = x*(y*x) = \n(x)y.
    \end{equation}
\end{theorem}

Linearizing Eq.~\eqref{equation:symmetric}, we obtain the identity
\begin{equation} \label{equation:lin-of-symm}
    (x*y)*z + (z*y)*x = x*(y*z) + z*(y*x) = \n(x, z)y,
\end{equation}
which will be heavily used throughout most of the paper. Moreover, any symmetric composition algebra $\mathcal S$ satisfies
\begin{equation} \label{equation:xxxx}
    (x*x)*(x*x) = \n(x,x*x)x - \n(x)x*x
\end{equation}
for all $x \in \mathcal S$, see~\cite[(34.3)]{KMRT98}.
Together with Eq.~\eqref{equation:symmetric}, this means that the subalgebra generated by an element $x$ coincides with the linear span of the elements $x$ and $x*x$:
\begin{equation} \label{equation:subalgebra}
    \alg{x} = \spn\{x, x*x\}.
\end{equation}

An example of a symmetric composition algebra is provided by a Petersson algebra.

\begin{definition}[{\cite[Definition~2.7]{Eld18}}]
    Let $(\mathcal{C}, \cdot, \n)$ be a Hurwitz algebra over a field~$\F$, and let $\tau \in \Aut(\mathcal{C}, \cdot, \n)$ be an automorphism such that $\tau^3 = \id$. Define a new multiplication on $\mathcal{C}$ by the formula
    \begin{equation} \label{equation:petersson}
        x * y = \tau(\overline{x}) \cdot \tau^2(\overline{y}).
    \end{equation}
    Then the algebra $(\mathcal{C}, *, \n)$ is called a {\em Petersson algebra} and is denoted by $\mathcal{C}_{\tau}$.
\end{definition}

\begin{example}
    The Petersson algebra corresponding to the identity automorphism, that is, the algebra $(\mathcal C, *, \n)$ with the multiplication
    \begin{equation} \label{equation:para-Hurwitz-multiplication}
        x * y = \overline x \cdot \overline y,
    \end{equation}
    is called a {\em para-Hurwitz} algebra. The unity~$1$ of the algebra $\mathcal C$ is called the para-unit of the algebra $(\mathcal C, *, \n)$ and is denoted by $e$. It satisfies the condition
    \(
    e*x = x*e = \overline x
    \)
    for all $x \in \mathcal C$. 
\end{example}

Note that the unity~$1$ of the algebra $\mathcal C$ corresponds to a nonzero idempotent element in~$\mathcal{C}_{\tau}$. The following statement shows that any symmetric composition algebra with nonzero idempotents can be represented as a Petersson algebra for a suitable choice of a Hurwitz algebra and an automorphism on it.

\begin{proposition}[{\cite[p.~1042]{Eld18}}] \label{proposition:reverse-Petersson}
    Let $(\mathcal{S}, *, \n)$ be a symmetric composition algebra, and let $e \in \mathcal{S}$ be a nonzero idempotent. Then the mapping
    \[
        \tau: x \mapsto e*(e*x) = \n(e,x)e - x*e
    \]
    is an automorphism of $(\mathcal{S}, *, \n)$ with $\tau^3 = \id$. Besides, a new multiplication can be defined on $\mathcal{S}$ by
    \[
        x \cdot y = (e*x)*(y*e),
    \]
    and then $(\mathcal{S}, \cdot, \n)$ is a Hurwitz algebra with unity $e$. Moreover, $\tau$ is also an automorphism of $(\mathcal{S}, \cdot, \n)$. The algebra $(\mathcal{S}, *, \n)$ is the Petersson algebra constructed from the Hurwitz algebra $(\mathcal{S}, \cdot, \n)$ and its automorphism $\tau$, that is, Eq.~\eqref{equation:petersson} holds.
\end{proposition}

\subsection{Okubo algebras}

We follow the definition of Okubo algebras given in~\cite{Eld18}. Consider a natural order $3$ automorphism of the Zorn vector-matrix algebra defined as follows:
\[
    \tau_{st} : 
    \begin{pmatrix}
        a&(\mu_1, \mu_2, \mu_3)\\
        (\nu_1, \nu_2, \nu_3)&b\\
    \end{pmatrix}
    \mapsto
    \begin{pmatrix}
        a&(\mu_3, \mu_1, \mu_2)\\
        (\nu_3, \nu_1, \nu_2)&b\\
    \end{pmatrix}.
\]

\begin{definition}
    Let $(\mathcal{C}, \cdot, \n)$ be the Zorn vector-matrix algebra over an arbitrary field~$\F$. The Petersson algebra $\mathcal C_{\tau_{st}}$ is called the \emph{split Okubo algebra} over~$\F$.
\end{definition}

In what follows, $\overline \F$ denotes the algebraic closure of the field~$\F$. An algebra $\mathcal A$ over a field~$\F$ is called an $\F$-form of an algebra $\mathcal B$ over $\overline \F$ if $\mathcal A \otimes_{\F} \overline{\F} \cong \mathcal B$.

\begin{definition}
    An algebra $\Okubo$ over a field~$\F$ is called an {\em Okubo algebra} if it is an $\F$-form of the split Okubo algebra $\mathcal C_{\tau_{st}}$ over~$\overline{\F}$, that is, $\Okubo \otimes_{\F} \overline{\F} \cong \mathcal C_{\tau_{st}}$.
\end{definition}

An algebra $\mathcal{A}$ is called {\em flexible} if $(ab)a = a(ba)$ for all $a, b \in \A$. It follows immediately from Eq.~\eqref{equation:symmetric} that any symmetric composition algebra is flexible.

\begin{theorem}[{\cite[Theorem~3.2]{EM04}}] \label{theorem:flexible-composition-classification}
    Any finite-dimensional flexible composition algebra over an arbitrary field~$\F$ is either Hurwitz or symmetric.
\end{theorem}

\begin{theorem}[{\cite[Theorem~2.9]{Eld18}}] \label{theorem:symmetric-composition-classification}
    Any symmetric composition algebra over a field~$\F$ is either an $\F$-form of a para-Hurwitz algebra over~$\overline{\F}$, or an Okubo algebra.
\end{theorem}

\begin{theorem}[{\cite[p. 298]{Eld97}, \cite[Theorems 4.2 and 4.3]{EM91}, \cite[Lemma 3.3]{EP96}}]
\label{theorem:classification-of-para-Hurwitz-algebras}
    An algebra~$\mathcal A$ over a field~$\F$ is an $\F$-form of a para-Hurwitz algebra over $\overline{\F}$ if and only if one of the following conditions holds:
    \begin{enumerate}
        \item $\mathcal A$ is a para-Hurwitz algebra;
        \item $\dim \mathcal A = 2$ and there exists a basis $\{ u, v \}$ of~$\mathcal A$ such that
        \[
        u^2 = v, \quad uv = vu = u, \quad v^2 = \lambda u - v
        \]
        for some $\lambda \in \F$ such that the polynomial $t^3 - 3t - \lambda$ is irreducible over~$\F$.
    \end{enumerate}
\end{theorem}

\begin{proposition}[{\cite[Proposition~3.3]{Eld97}, \cite[(34.10)]{KMRT98}}] \label{proposition:idempotent-existence}
    Let $(\mathcal{S}, *, \n)$ be a symmetric composition algebra over a field $\F$, and suppose that there exists a nonzero element $x \in \mathcal{S}$ such that $\n(x, x*x) = 0$. Then $\mathcal{S}$ contains a nonzero idempotent.
\end{proposition}

\begin{theorem}[{\cite[Theorems A$'$ and B$'$]{EP96}}]  \label{theorem:Okubo-algebra-with-idempotents}
    A symmetric composition algebra~$\mathcal A$ over a field~$\F$ contains a nonzero idempotent if and only if~$\mathcal A$ is either a para-Hurwitz algebra, or an Okubo algebra with the multiplication table given by
    \begin{enumerate}
        \item Table~\ref{table:okubo-algebra-isotropic} for  $\alpha = 1$ and some $\beta \in \F \setminus \{ 0 \}$ if $\chrs \F = 3$;
        \item Table~\ref{table:okubo-algebra-idempotents} for some $\beta, \gamma \in \F \setminus \{ 0 \}$ if $\chrs \F \neq 3$. Such an Okubo algebra is isomorphic to the Petersson algebra constructed from the generalized octonion algebra $C(-1,\beta,\gamma)$ for a suitable choice of its automorphism, see Theorem~\ref{theorem:classification}.
    \end{enumerate}
\end{theorem}

\afterpage{
\begin{landscape}
\begin{table}[H]
\centering
\scalebox{0.95}{
$
\begin{array}{|c||cc|cc|cc|cc|}
\hline
\vphantom{\Big|} * & z_{1,0}  & z_{2,0} & z_{0,1} & z_{0,2}&  z_{1,1}& z_{2,2} & z_{1,2} & z_{2,1} \\\hline\hline
\vphantom{\Big|} z_{1,0} & z_{2,0} & 0 & -z_{1,1} & 0 &-z_{2,1} & 0 & 0 & -\alpha z_{0,1}\\
\vphantom{\Big|} z_{2,0} & 0 & \alpha z_{1,0} & 0 & -z_{2,2} & 0 & -\alpha z_{1,2} & -\alpha z_{0,2} & 0\\\hline
\vphantom{\Big|} z_{0,1} & 0 & -z_{2,1} & z_{0,2} & 0 & 0 & -\beta z_{2,0} & 0 & - z_{2,2}\\
\vphantom{\Big|} z_{0,2} & -z_{1,2} & 0 & 0 & \beta z_{0,1} & -\beta z_{1,0} & 0 & -\beta z_{1,1} & 0\\\hline
\vphantom{\Big|} z_{1,1} & 0 & -\alpha z_{0,1} & -z_{1,2}& 0 & z_{2,2} & 0 & -\beta z_{2,0} & 0\\
\vphantom{\Big|} z_{2,2} & -\alpha z_{0,2} & 0 & 0 & -\beta z_{2,1} & 0 & \alpha\beta z_{1,1} & 0 & -\alpha\beta z_{1,0}\\\hline
\vphantom{\Big|} z_{1,2} & -z_{2,2} & 0 & -\beta z_{1,0}& 0 & 0 & -\alpha\beta z_{0,1} & \beta z_{2,1} & 0\\
\vphantom{\Big|} z_{2,1} & 0 & -\alpha z_{1,1} & 0 & -\beta z_{2,0} & -\alpha z_{0,2} & 0 & 0 & \alpha z_{1,2}\\\hline
\end{array}
$
}
\caption{\label{table:okubo-algebra-isotropic} Multiplication table of the Okubo algebra $\Okubo_{\alpha,\beta}$.}
\end{table}

\begin{table}[H]
\centering
\scalebox{0.95}{
$
\begin{array}{|c||cc|cc|cc|cc|}
\hline
\vphantom{\Big|} * & x_0 & x_1 & x_2 & x_3 & x_4 & x_5 & x_6 & x_7 \\\hline\hline
\vphantom{\Big|} x_0 & x_0 & -x_0 - x_1 & -x_2 & -x_3 & x_4 + x_5 & -x_4 & x_6 + x_7 & -x_6\\
\vphantom{\Big|} x_1 & -x_0 - x_1 & x_1 & x_2 + x_3 & -x_2 & -x_5 & x_4 + x_5 & -x_6 & -x_7\\\hline
\vphantom{\Big|} x_2 & -x_2 & -x_3 & \beta x_0 & -\beta (x_0 + x_1) & -x_6 - x_7 & x_6 & -\beta (x_4 + x_5) & \beta x_4\\
\vphantom{\Big|} x_3 & -x_3 & x_2 + x_3 & \beta x_1 & \beta x_0 & x_6 & x_7 & \beta x_5 & -\beta (x_4 + x_5)\\\hline
\vphantom{\Big|} x_4 & -x_5 & x_4 + x_5 & -x_7 & x_6 + x_7 & -\gamma (x_0 + x_1) & \gamma x_1 & -\gamma x_3 & \gamma (x_2 + x_3)\\
\vphantom{\Big|} x_5 & x_4 + x_5 & -x_4 & x_6 + x_7 & -x_6 & \gamma x_0 & -\gamma (x_0 + x_1) & -\gamma x_2 & -\gamma x_3\\\hline
\vphantom{\Big|} x_6 & -x_7 & -x_6 & -\beta x_5 & -\beta x_4 & -\gamma (x_2 + x_3) & \gamma x_3 & -\beta \gamma x_1 & \beta \gamma (x_0 + x_1)\\
\vphantom{\Big|} x_7 & x_6 + x_7 & -x_7 & \beta (x_4 + x_5) & -\beta x_5 & \gamma x_2 & -\gamma (x_2 + x_3) & -\beta \gamma x_0 & -\beta \gamma x_1\\\hline
\end{array}
$
}
\caption{\label{table:okubo-algebra-idempotents} Multiplication table of an Okubo algebra with nonzero idempotents, $\chrs \F \neq 3$.}
\end{table}
\end{landscape}
}

The values of the norm on the elements of an Okubo algebra are completely recovered from its multiplication table by means of Eq.~\eqref{equation:symmetric}; to this end, it suffices to compute the value of $\n(\cdot)$ on the basis elements and their sums. For Table~\ref{table:okubo-algebra-idempotents} we obtain the following relations:
\begin{equation}
\label{equation:norm-of-Okubo-with-idempotents}
\begin{aligned}
    &\n(x_0) = \n(x_1) = 1, & \qquad &\n(x_4) = \n(x_5) = -\gamma, \\
    &\n(x_2) = \n(x_3) = -\beta, & \qquad &\n(x_6) = \n(x_7) = \beta \gamma, \\
    &\rlap{$\scpr{x_i}{x_j} =
    \begin{cases}
        2 \n(x_i), & \text{if } i = j, \\ 
        - \n(x_i), & \text{if } \{i, j\} = \{2k, 2k+1\}, \\
        0, & \text{otherwise},
    \end{cases}$}
\end{aligned}
\end{equation}
where $0 \leq i, j \leq 7$. They can also be obtained by computing the values of the norm on the suitable basis elements of the generalized octonion algebra $C(-1,\beta,\gamma)$, since a Hurwitz algebra and a corresponding Petersson algebra have the same norm.

In the general case, the multiplication table~\ref{table:okubo-algebra-isotropic} defines Okubo algebras of the form $\Okubo_{\alpha,\beta}$ with nonzero parameters $\alpha, \beta \in \F$, where the field~$\F$ may be arbitrary. Their basis elements satisfy the relations
\begin{align}
    &\n(z_{i, j}) = 0, \label{equation:norm-of-basis}\\
    &\n(z_{i, j}, z_{i', j'}) = 
    \begin{cases} 
    \alpha^{(i+i')/3} \beta^{(j+j')/3}, & \text{ if } i + i' \equiv  j + j' \equiv 0  \pmod{3}, \\
    0, & \text{ otherwise},
    \end{cases} \label{equation:scpr-of-basis}
\end{align}
where $0 \leq i, j, i', j' \leq 2$ and $(i, j) \neq (0,0) \neq (i', j')$, see~\cite[Section~1]{Eld23}. By \cite[Theorem~7]{Eld99} and \cite[Theorem~4.2]{Eld23}, the algebras $\Okubo_{\alpha,\beta}$ are exactly the Okubo algebras with isotropic norm. For any field $\F$ the algebra $\Okubo_{1,1}$ is isomorphic to the split Okubo algebra, see~\cite[pp.~1095--1097]{EP96}.

If $\chrs \F \neq 3$ and $\F$ contains a primitive cube root of unity $\omega$, then the split Okubo algebra also admits a matrix description, see~\cite[Section~1]{Eld99}. On the space $\frsl_3(\F)$ of traceless $3 \times 3$ matrices one introduces the multiplication
\begin{equation} \label{equation:pseudo-octonions-multiplication}
x*y = \mu xy + (1 - \mu) yx - \frac{1}{3} \tr(xy)I
\end{equation}
and the norm
\[
\n(x) = -\frac{1}{3} \s(x),
\]
where $\mu = (1-\omega)/3$, $I \in M_3(\F)$ is the identity matrix, and $\s(x)$ is the quadratic form appearing as the coefficient of $\lambda$ in the characteristic polynomial of the matrix $x \in M_3(\F)$:
\[
	\det(\lambda I - x) = \lambda^3 - \tr(x)\lambda^2 + \s(x)\lambda - \det(x).
\]
By~\cite[p.~1027, Lemma]{Fau88}, the identity
\[ 2\s(x) = \tr (x)^2 - \tr(x^2)\]
holds, hence for $\chrs \F \neq 2$ and all $x \in \frsl_3(\F)$ we obtain
\[
	\n(x) = \dfrac{1}{6}\tr(x^2).
\]
The algebra $(\frsl_3(\F), *, \n)$ is denoted by $P_8(\F)$ and is called the {\em pseudo-octonion} algebra.

\begin{proposition}[{\cite[Section~1]{Eld23}}] \label{proposition:split-pseudo-octonion}
    Let $\chrs \F \neq 3$, and let $\F$ contain a primitive cube root of unity $\omega$. Then the split Okubo algebra $\Okubo_{1,1}$ is isomorphic to the pseudo-octonion algebra $P_8(\F)$.
\end{proposition}

\section{Subalgebras generated by a single element}
\label{section:two-dim-comp-subalgebras}

By Eq.~\eqref{equation:subalgebra}, the subalgebra $\alg{x}$ generated by an arbitrary nonzero element~$x$ of a symmetric composition algebra~$\mathcal S$ has dimension at most two. In this section we examine in detail both possible values of the dimension and study the properties of the elements for which they are attained. In particular, we obtain the explicit form of the centralizer of an arbitrary element that generates a two-dimensional composition subalgebra. We also determine the conditions under which a subalgebra of the form $\alg{x}$ contains an element that generates a one-dimensional subalgebra.

\begin{definition}
    Let $\A$ be an arbitrary algebra. The {\em centralizer} of an element~$a \in \A$ is the set of elements in $\A$ that commute with it:
\[
    C_\A(a) = \big\{ b \in \A \mid ab=ba \big\}.
\]
\end{definition}

\begin{proposition}
\label{proposition:centralizer-algx}
    Let $(\mathcal S, *, \n)$ be a symmetric composition algebra, and $x \in \mathcal S$ be such that $(\alg{x},*,\n)$ is a two-dimensional composition subalgebra, that is, the restriction of the norm to $\alg{x}$ is nonsingular. Then $C_{(\mathcal S, *, \n)}(x) = \alg{x}$.
\end{proposition}

\begin{proof}
    Let $z \in C_{(\mathcal S, *, \n)}(x)$. Then Eq.~\eqref{equation:lin-of-symm} implies
    \[
        (x*x)*z + (z*x)*x = x*(x*z) + z*(x*x) = \scpr{x}{z}x,
    \]
    and, by Eq.~\eqref{equation:symmetric}, we have $(x*z)*x = x*(z*x) = \n(x)z$. Hence
    \begin{equation}
    \label{equation:x-z-x}
        (x*x)*z = z*(x*x) = \scpr{x}{z}x - \n(x)z,
    \end{equation}
    that is, $z \in C_{(\mathcal S, *, \n)}(x*x)$.
    Therefore, $z \in C_{(\mathcal S, *, \n)}(y)$ for any $y \in \alg{x}$, so we obtain
    \begin{equation}
    \label{equation:x-z-yy}
        (y*y)*z = z*(y*y) = \scpr{y}{z}y - \n(y)z.
    \end{equation}
    Setting $y = x*x$ and using Eq.~\eqref{equation:xxxx}, we get
    \[
        \scpr{x}{x*x} x*z - \n(x)(x*x)*z = \scpr{x*x}{z}x*x - \n(x)^2 z.
    \]
    Substituting the expression~\eqref{equation:x-z-x}, we have
    \begin{equation}
    \label{equation:x-z-xx}
        \scpr{x}{x*x} x*z = \n(x)\scpr{x}{z}x + \scpr{x*x}{z}x*x - 2 \n(x)^2 z.
    \end{equation}
    Linearizing the identity~\eqref{equation:x-z-yy}, we obtain
    \[
    (u*v + v*u)*z = 
    \scpr{u}{z}v + \scpr{v}{z}u - \scpr{u}{v}z
    \]
    for all $u, v \in \alg{x}$. Setting $u = x$ and $v = x*x$, we have
    \[
        2 \n(x) x*z = \scpr{x}{z}x*x + \scpr{x*x}{z} x - \scpr{x}{x*x}z.
    \]
    Multiplying this equation by $\scpr{x}{x*x}$ and subtracting Eq.~\eqref{equation:x-z-xx} multiplied by $2\n(x)$, we see that
    \[
        (4 \n(x)^3 - \scpr{x}{x*x}^2) z \in \alg{x}.
    \]
    But in the basis $\{x, x*x\}$ the matrix of the bilinear form $\scpr{\cdot}{\cdot}$ has determinant equal to $4 \n(x)^3 - \scpr{x}{x*x}^2$, which is nonzero due to the nondegeneracy of $\scpr{\cdot}{\cdot}$ on $\alg{x}$. Therefore, $z \in \alg{x}$.
\end{proof}

The following statement was formulated in~\cite{Zhilina-Pavlinov} for Okubo algebras, but its proof is valid verbatim for an arbitrary symmetric composition algebra.

\begin{proposition}[{\cite[Proposition 2.8]{Zhilina-Pavlinov}}] \label{proposition:quadratic-subalgebra}
    Let $(\mathcal S, *, \n)$ be a symmetric composition algebra over an arbitrary field~$\F$, and let $x \in \mathcal{S} \setminus \{ 0 \}$.

    The condition $\dim (\alg{x}) = 1$ is equivalent to the equality $x*x = \lambda x$ for some $\lambda \in \F$. In this case $\n(x) = \lambda^2$, and if $\lambda \neq 0$, then $x / \lambda$ is a nonzero idempotent.

    Thus, $\dim (\alg{x}) = 2$ if and only if one of the following three conditions holds:
    \begin{enumerate}
        \item $\n(x) \neq \lambda^2$ for any $\lambda \in \F$,
        \item $\n(x) = \lambda^2$ for some $0 \neq \lambda \in \F$, and the set $\F x$ contains no nonzero idempotent,
        \item $\n(x) = 0$ and $x*x \neq 0$.
    \end{enumerate}
\end{proposition}

\begin{notation}
    The set $\mathcal E = \mathcal E(\mathcal S)$ consists of those nonzero elements $x \in \mathcal S$ which satisfy $x*x \in \F x$, that is, $\dim (\alg{x}) = 1$.
\end{notation}

The proof of the next proposition uses the notion of a nonderogatory matrix, whose centralizer is well known.

\begin{definition}
    A matrix $A \in M_n(\F)$ is called {\em nonderogatory} if its minimal and characteristic polynomials coincide.
\end{definition}
    
In particular, if the characteristic polynomial splits into linear factors over $\F$, then $A$ is nonderogatory if and only if each of its eigenvalues has geometric multiplicity~$1$.
	
\begin{theorem}[{\cite[Theorem 3.2.4.2, Problem 3.2.P2]{Horn}}]
    \label{theorem:commutation-of-nonderogatory-matrix}
    A matrix $a \in M_n(\F)$ is nonderogatory if and only if $C_{M_n(\F)}(a)$ coincides with the unital subalgebra $\F[a]$ generated by the matrix $a$.
\end{theorem}

\begin{proposition}
\label{proposition:dim-of-centralizer}
    Let $\Okubo$ be an Okubo algebra over a field~$\F$, $\chrs \F \neq 3$, and let $x \in \Okubo \setminus \{ 0 \}$. Then
    \[
    \dim C_\Okubo(x) = 
    \begin{cases}
        2, & x \notin \mathcal E,\\
        4, & x \in \mathcal E.
    \end{cases}
    \]
\end{proposition}

\begin{proof}
    We have $C_\Okubo(x) = \ker(L_x - R_x)$, where $L_x$ and $R_x$ are the operators of left and right multiplication by $x$, respectively. Hence $\dim C_\Okubo(x)$ does not change when we pass from the field $\F$ to its algebraic closure $\overline{\F}$ and thus obtain the split Okubo algebra $\Okubo_{\overline{\F}} = \Okubo \otimes_{\F} \overline{\F}$ over $\overline{\F}$. The dimension of $\alg{x}$ is also invariant under the field extension, so for $x \in \Okubo$ the conditions $x \in \mathcal{E}(\Okubo)$ and $x \in \mathcal{E}(\Okubo_{\overline{\F}})$ are equivalent.
    Therefore, we may assume that $\F = \overline{\F}$ and $\Okubo = P_8(\F)$.

    It follows from Eq.~\eqref{equation:pseudo-octonions-multiplication} that two elements of $P_8(\F)$ commute under the multiplication~``$*$'' if and only if they commute under matrix multiplication, see also~\cite[Remark~3.1]{Zhilina-Pavlinov}. Since $M_3(\F) = \F I \oplus \frsl_3(\F)$, we have $C_{M_3(\F)}(x) = \F I \oplus C_\Okubo(x)$. In particular, $\dim C_\Okubo(x) = \dim C_{M_3(\F)}(x) - 1$.

    Let us show that a nonzero matrix $x \in P_8(\F)$ is nonderogatory if and only if $x*x \notin \F x$, that is, $x \notin \mathcal{E}$. Suppose that $x$ is derogatory, i.e., its minimal polynomial has degree at most two. Clearly, the degree cannot be equal to one, since in this case $\tr(x) = 0$ would imply $x = 0$. Hence $x^2 = \alpha x + \beta I$, where $\alpha, \beta \in \F$, so we have $x*x = x^2 - \frac{1}{3} \tr(x^2) I = \alpha x + \gamma I$ for some $\gamma \in \F$. It follows from $\tr(x*x) = \tr(x) = 0$ that $\gamma = 0$ and $x*x = \alpha x \in \F x$. Conversely, $x*x = \lambda x$ implies $x^2 = \lambda x + \frac{1}{3} \tr(x^2) I$, that is, $x$ is derogatory.

    If the matrix $x$ is nonderogatory, then, by Theorem~\ref{theorem:commutation-of-nonderogatory-matrix}, $C_{M_3(\F)}(x) = \F[x]$, so $\dim C_{M_3(\F)}(x) = 3$. Hence $\dim C_\Okubo(x) = 2$.
    
    The possible Jordan normal forms of a nonzero traceless derogatory matrix are
    \[
    \begin{pmatrix}
        0 & 1 & 0\\
        0 & 0 & 0\\
        0 & 0 & 0
    \end{pmatrix}
    \quad \text{or} \quad
    \begin{pmatrix}
        \alpha & 0 & 0\\
        0 & \alpha & 0 \\
        0 & 0 & -2\alpha
    \end{pmatrix}, \quad 0 \neq \alpha \in \F.
    \] 
    In both cases $\dim C_{M_3(\F)}(x) = 5$, that is, $\dim C_\Okubo(x) = 4$.
\end{proof}

\begin{lemma}
\label{lemma:two-dim-comp-subalgebra-without-idempotents}
    Let $(\mathcal S, *, \n)$ be a symmetric composition algebra over a field~$\F$, and let $x \in \mathcal S \setminus \{ 0 \}$.
    The following conditions are equivalent:
    \begin{enumerate} 
        \item $\alg{x}$ contains no elements of the set $\mathcal{E}$;
        \item the polynomial $\chi_x(t) = t^3 - 3 \n(x) t - \scpr{x}{x*x}$ is irreducible over $\F$.
    \end{enumerate}
\end{lemma}

\begin{proof}
    First consider the case $x \in \mathcal{E}$. Since $x*x = \lambda x$ for some $\lambda \in \F$, Proposition~\ref{proposition:quadratic-subalgebra} implies that $\n(x) = \lambda^2$ and $\scpr{x}{x*x} = \lambda \scpr{x}{x} = 2 \lambda \n(x) = 2 \lambda^3$. Then the polynomial $\chi_x(t) = (t+\lambda)^2(t-2\lambda)$ is reducible, while $x \in \alg{x}$ is an element of the set $\mathcal{E}$.
    
    Now we prove the statement in the case $\dim(\alg{x}) = 2$. The polynomial $\chi_x$ has degree~$3$, hence its irreducibility is equivalent to the absence of roots $\lambda \in \F$.
    
    $(1) \Rightarrow (2)$. Suppose that $\chi_x$ is reducible over $\F$, that is, there exists $\lambda \in \F$ such that $\chi_x(\lambda) = 0$. Using Eqs.~\eqref{equation:symmetric} and~\eqref{equation:lin-of-symm}, we obtain that
    $y = \lambda x + x*x \in \alg{x}$ satisfies
    \begin{align*}
        y*y &= (\lambda x + x*x)*(\lambda x + x*x) \\
        &= \lambda^2 x*x + 2\lambda \n(x)x + \n(x,x*x)x - \n(x)x*x \\
        &= (\lambda^3 - \lambda \n(x))x + (\lambda^2 - \n(x))x*x = (\lambda^2 - \n(x))y,
    \end{align*}
    that is, $y \in \mathcal{E}$.

    $(2) \Rightarrow (1)$. Suppose that $0 \neq y = \alpha x + \beta x*x \in \mathcal E \cap \alg{x}$. If $y*y = \gamma y$ for $\gamma \in \mathbb{F}$, then we obtain the system
    \[
        2\alpha \beta \n(x) + \beta^2 \scpr{x}{x*x} = \gamma \alpha, \qquad \alpha^2 - \beta^2 \n(x) = \gamma \beta.
    \]
    If $\beta = 0$, then the second equation implies $\alpha^2 = 0$, that is, $y = 0$. Hence $\beta \neq 0$, and we may consider $\lambda = \alpha/\beta$. Let us rewrite the system above in the equivalent form:
    \[
        \beta (2 \lambda \n(x) + \scpr{x}{x*x}) = \gamma\lambda, \qquad \beta (\lambda^2 - \n(x)) = \gamma.
    \]
    Multiplying the second equation by~$\lambda$ and comparing, we obtain
    \[
        \lambda^3 - 3 \n(x) \lambda - \scpr{x}{x*x} = 0,
    \]
    that is, $\chi_x(\lambda) = 0$, and $\chi_x$ is reducible over $\F$.
\end{proof}

The following lemma establishes the main properties of the elements $x$ for which the polynomial $\chi_x$ is irreducible.

\begin{lemma}
\label{lemma:irreducible-characteristic-polynomial-properties}
    Let $(\mathcal S, *, \n)$ be a symmetric composition algebra over a field~$\F$, and let $x \in \mathcal S$ be such that $\chi_x$ is irreducible over $\F$. Then
    \begin{enumerate} 
        \item $(\alg{x},*,\n)$ is a two-dimensional composition subalgebra;
        \item for each $0 \neq y \in \alg{x}$ we have $\alg{x} = \alg{y}$;
        \item for each $0 \neq y \in \alg{x}$ we have $C_{(\mathcal S, *, \n)}(y) = \alg{x}$;
        \item for each $0 \neq y \in C_{(\mathcal S, *, \n)}(x)$ the polynomial $\chi_y$ is irreducible over~$\F$.
    \end{enumerate}
\end{lemma}

\begin{proof}
    By Lemma~\ref{lemma:two-dim-comp-subalgebra-without-idempotents}, $\alg{x}$ contains no elements of the set $\mathcal{E}$, so $\dim (\alg{y}) = 2$ for all nonzero $y \in \alg{x}$. Hence $\alg{y} = \alg{x}$, which proves item~(2).
        
    In the basis $\{x, x*x\}$ the matrix of the bilinear form $\scpr{\cdot}{\cdot}$ has determinant $\delta = 4 \n(x)^3 - \scpr{x}{x*x}^2$. Suppose that $\delta = 0$. If $\chrs \F = 2$ or $\n(x) = 0$, then $\scpr{x}{x*x} = 0$, and $\chi_x(t) = t(t^2 - 3 \n(x))$ is a reducible polynomial. Hence $\chrs \F \neq 2$ and $\n(x) \neq 0$. Setting $\lambda = - \scpr{x}{x*x}/(2\n(x))$ gives $\chi_x(\lambda) = 0$, so $\chi_x$ is reducible, a contradiction. Therefore, $\delta \neq 0$ and the bilinear form $\scpr{\cdot}{\cdot}$ is nondegenerate on $\alg{x}$. This proves item~(1).

    Items (3--4) follow from items (1--2), Proposition~\ref{proposition:centralizer-algx}, and Lemma~\ref{lemma:two-dim-comp-subalgebra-without-idempotents}.
\end{proof}

\begin{remark}
\label{remark:irreducible-ch-for-para-Hurwitz}
Although Lemmas~\ref{lemma:two-dim-comp-subalgebra-without-idempotents} and~\ref{lemma:irreducible-characteristic-polynomial-properties} are formulated and proved for an arbitrary symmetric composition algebra, no element $x$ of a para-Hurwitz algebra satisfies the assumption that the polynomial $\chi_x$ is irreducible.

Indeed, using the identity~\eqref{equation:ch}, one can verify that for any $x \in \mathcal{S} = (\mathcal{C}, *, \n)$ we have $\n(x,x*x) = \t(x)^3 - 3 \n(x) \t(x)$, so $\chi_x(\t(x)) = 0$, and $\chi_x$ is reducible.

Moreover, for any nonzero $x \in (\mathcal{C}, *, \n)$ we have either $x \in \mathcal{E} \cap \alg{x}$ or $x \notin \mathcal{E}$, that is, $\dim(\alg{x}) = 2$. In the second case we obtain $\alg{x} = \F e + \F x$, and the para-unit $e$ is a nonzero idempotent in $\alg{x}$. Thus, $\alg{x}$ always contains an element of~$\mathcal{E}$.
\end{remark}

\section{A path of length $2$ between elements which generate one-di\-men\-sional subalgebras}
\label{section:path-of-len-2-between-quasi-idempotents}

Consider the commuting graph $\Gamma_C(\Okubo)$ of an Okubo algebra $\Okubo$ over an arbitrary field~$\F$. It follows from Definition~\ref{definition:graphs} and the next proposition that the set of vertices of $\Gamma_C(\Okubo)$ is $\mathbb{P}(\Okubo)$, i.e., the set of lines passing through the nonzero elements of~$\Okubo$.

\begin{proposition}[{\cite[Eq.~(2.10)]{Eld15}, \cite[Remark~2.6]{Zhilina-Pavlinov}}]
    The commutative center of an Okubo algebra $\Okubo$ over an arbitrary field $\F$ is trivial, namely, $C_{\Okubo} = \{ 0 \}$.
\end{proposition}

In this section we show that those vertices of $\Gamma_C(\Okubo)$ that correspond to the elements of~$\mathcal E$ belong to the same connected component, and the distance between them is at most two. First of all, we recall and refine the existing results on the shortest path between idempotents in $\Gamma_C(\Okubo)$.

\begin{notation}
    We will use the notation $[a] \leftrightarrow [b]$ to indicate that the vertices $[a]$ and~$[b]$ of the graph $\Gamma_C(\A)$ commute (that is, either coincide or are adjacent).
\end{notation}

\begin{lemma}[{\cite[Lemmas 4.1 and 4.2]{Zhilina-Pavlinov}}] \label{lemma:length-two-path-idempotents}
    Let $e, f \in \Okubo$ be nonzero idempotents. Consider the element
    \begin{align*}
    x &= e*f + f*e - e - f \\
    &= (e+f)*(e+f) - 2(e+f) \\
    &= -(e-f)*(e-f).
    \end{align*}
    If $x \neq 0$, then $[e] \leftrightarrow [x] \leftrightarrow [f]$ in $\Gamma_C(\Okubo)$. If $x = 0$, then $f = e + z$, where
            \begin{enumerate}
                \item $\n(z) = \n(e,z) = 0$,
                \item $z*z = 0$,
                \item $z = e*z + z*e$.
            \end{enumerate}
\end{lemma}

\begin{theorem}[{\cite[Corollary 4.6]{Zhilina-Pavlinov}}] \label{theorem:idempotents-distance-two}
    Let $\Okubo$ be an Okubo algebra over an arbitrary field~$\F$, and let $e, f \in \Okubo$ be nonzero idempotents. Then $\D([e],[f]) \leq 2$ in $\Gamma_C(\Okubo)$.
\end{theorem}

The following statement describes the form of an element which connects a pair of idempotents in the commuting graph of an Okubo algebra.

\begin{proposition} \label{proposition:middle-element}
    One can choose $y \in \mathcal{E}$ such that $[e] \leftrightarrow [y] \leftrightarrow [f]$ in $\Gamma_C(\Okubo)$.
\end{proposition}

\begin{proof}
    First consider the case $x \neq 0$ in Lemma~\ref{lemma:length-two-path-idempotents}. Setting $t = e-f$ gives $x = -t*t$. By Definition~\ref{definition:symmetric-composition} and Proposition~\ref{proposition:quadratic-subalgebra},
    \begin{align*}
        \n(t) &= \n(e-f) = \n(e) + \n(f) - \n(e,f) = 2 - \n(e,f),\\
        \n(t,t*t) &= \n(e-f,e+f-e*f-f*e) \\
        &= \n(e,e) +\n(e,f) -2\n(e*e,f) - \n(f,e) - \n(f,f) + 2\n(f*f,e) = 0.
    \end{align*}
    By Eq.~\eqref{equation:xxxx},
    \[
        x*x = (t*t)*(t*t) = \n(t,t*t)t - \n(t)t*t = (2-\n(e,f)) x,
    \]
    that is, $x \in \mathcal{E}$.

    Now let $x=0$. If $e = f$, we set $y = e$; otherwise $z \neq 0$. If $\chrs \F = 3$, then, according to the proof of \cite[Corollary~4.6]{Zhilina-Pavlinov}, one can take $y = z + e*z$ or $y = z$. In both cases $y*y=0$, since Eqs.~\eqref{equation:symmetric} and~\eqref{equation:lin-of-symm} imply
    \begin{align*}
        (z+e*z)*(z+e*z) &= z*z+ z*(e*z) + (e*z)*z + (e*z)*(e*z)\\
        &= \n(z) e + \n(e,z)z - (z*z)*e + \n(e,e*z)z - ((e*z)*z)*e \\
        &= \n(e*e,z)z = \n(e,z)z = 0.
    \end{align*}
    If $\chrs \F \neq 3$, then, passing to the algebraic closure $\overline{\F}$ of the field~$\F$, we obtain the Okubo algebra $\Okubo_{\overline{\F}} = \Okubo \otimes_{\F} \overline{\F}$ over the field $\overline{\F}$, and then $\Okubo_{\overline{\F}} = P_8(\overline{\F})$ is the pseudo-octonion algebra. The elements $e, z \in P_8(\overline{\F})$ still satisfy conditions (1--3) of Lemma~\ref{lemma:length-two-path-idempotents}, so, by~\cite[Lemma~4.5]{Zhilina-Pavlinov}, up to conjugation by matrices from $GL_3(\overline{\F})$, they have the form
        \[
        z = \begin{pmatrix}
			0 &  0 & 1 \\
			0 & 0 & 0 \\
			0 & 0 & 0
		\end{pmatrix}, \quad
        e \in \left\{ \begin{pmatrix}
			-1 &  0 & 0 \\
			0 & -1 & 0 \\
			0 & 0 & 2
		\end{pmatrix}, \; \begin{pmatrix}
			2 &  0 & 0 \\
			0 & -1 & 0 \\
			0 & 0 & -1
		\end{pmatrix}
        \right\}.
        \]
    Without loss of generality we consider only the first option for the value of~$e$. It follows from Eq.~\eqref{equation:pseudo-octonions-multiplication} that a matrix $y \in P_8(\overline{\F})$ commutes with the matrices $z$ and~$e$ in $P_8(\overline{\F})$ if and only if it commutes with them with respect to the standard matrix multiplication. Writing out these conditions explicitly and using the equality $\tr(y) = 0$, we obtain
    \[
    y = \alpha \begin{pmatrix}
			-1 &  0 & 0 \\
			0 & 2 & 0 \\
			0 & 0 & -1
		\end{pmatrix} +
        \begin{pmatrix}
			0 & \beta & 0 \\
			0 & 0 & 0 \\
			0 & 0 & 0
		\end{pmatrix}
    \]
    for some $\alpha, \beta \in \overline{\F}$. Then
    \[
    y*y= \alpha^2 \begin{pmatrix}
			-1 &  0 & 0 \\
			0 & 2 & 0 \\
			0 & 0 & -1
		\end{pmatrix} +
        \begin{pmatrix}
			0 & \alpha \beta & 0 \\
			0 & 0 & 0 \\
			0 & 0 & 0
		\end{pmatrix} = \alpha y.
    \]
    Let us return to the original field $\F$. Since the existence of nonzero solutions of a system of linear algebraic equations does not depend on passing to the algebraic closure of the field, $\{ 0 \} \neq C_{P_8(\overline{\F})}(e) \cap C_{P_8(\overline{\F})}(z) = \ker_{\overline{\F}}(L_e - R_e) \cap \ker_{\overline{\F}}(L_z - R_z)$ implies the existence of a nonzero element $y' \in \ker_{\F}(L_e - R_e) \cap \ker_{\F}(L_z - R_z) = C_{\Okubo}(e) \cap C_{\Okubo}(z)$. The elements $y'*y'$ and $y'$ are linearly dependent in $P_8(\overline{\F})$, hence they are linearly dependent in~$\Okubo$ as well, and therefore $y' \in \mathcal{E}$.
\end{proof}

The results of the statements~\ref{lemma:length-two-path-idempotents}--\ref{proposition:middle-element} can be naturally generalized to a wider class of elements.

\begin{lemma}
\label{lemma:length-two-path-quasi-idempotents}
    Let $\mathcal S$ be a symmetric composition algebra, and let $x, y \in \mathcal S \setminus \{ 0 \}$ be such that
    \[
    x*x = \lambda x, \qquad y*y = \mu y
    \]
    for some $\lambda, \mu \in \F$, that is, $x, y \in \mathcal{E}$. Consider the element
    \[
    w = x*y + y*x - \mu x - \lambda y = (x+y)*(x+y) - (\lambda + \mu)(x+y).
    \]
    Then $w$ commutes with $x$ and $y$.
\end{lemma}

\begin{proof}
    By Proposition~\ref{proposition:quadratic-subalgebra}, we have $\n(x) = \lambda^2$ and $\n(y) = \mu^2$.
    Using Eqs.~\eqref{equation:symmetric} and~\eqref{equation:lin-of-symm}, one can easily verify that
    \begin{align*}
        x*w &= x*(x*y) + x*(y*x) - \mu x*x - \lambda x*y \\
        &= \n(x,y) x - y*(x*x) + \n(x)y - \lambda \mu x - \lambda x*y \\
        &= (\n(x,y) - \lambda \mu)x + \lambda^2 y - \lambda x*y - \lambda y*x,\\
        w*x &= (x*y)*x + (y*x)*x - \mu x*x - \lambda y*x \\
        &= \n(x)y + \n(x,y) x - (x*x)*y - \lambda \mu x - \lambda y*x \\
        &= (\n(x,y) - \lambda \mu)x + \lambda^2 y - \lambda x*y - \lambda y*x,
    \end{align*}
    that is, $x*w = w*x$. Similarly, $y*w = w*y$.
\end{proof}

\begin{lemma} \label{lemma:middle-element-quasi-idempotents}
    If $w \neq 0$ in Lemma~\ref{lemma:length-two-path-quasi-idempotents}, then $w \in \mathcal{E}$.
\end{lemma}

\begin{proof}
    Setting $t = x+y$ and applying Proposition~\ref{proposition:quadratic-subalgebra}, we obtain
    \begin{align*}
        \n(t) &= \n(x+y) = \n(x) + \n(y) + \n(x,y) = \lambda^2 + \mu^2 + \n(x,y),\\
        \n(t,t*t) &= \n(x+y,\lambda x + \mu y +x*y+y*x) \\
        &= \lambda \n(x,x) + \mu \n(x,y) + 2\n(x*x,y) + \lambda \n(y,x) + \mu \n(y,y) + 2\n(y*y,x) \\
        &= 2\lambda^3 + 2\mu^3 + 3(\lambda + \mu)\n(x,y) = (\lambda + \mu) (2\lambda^2 - 2\lambda \mu + 2\mu^2 + 3\n(x,y)).
    \end{align*}
    Then $w = t*t-(\lambda + \mu)t$ and, by Eq.~\eqref{equation:xxxx}, we have
    \begin{align*}
        w*w &= (t*t-(\lambda + \mu)t)*(t*t-(\lambda + \mu)t) \\
        &= \n(t,t*t)t - \n(t)t*t - 2(\lambda + \mu)\n(t)t + (\lambda + \mu)^2 t*t \\
        &= ((\lambda + \mu)^2-\n(t))t*t + (\n(t,t*t) - 2(\lambda + \mu)\n(t))t \\
        &= (2\lambda \mu - \n(x,y))t*t - (\lambda + \mu)(2\lambda \mu -\n(x,y))t\\
        &= (2\lambda \mu - \n(x,y))w,
    \end{align*}
    that is, $w \in \mathcal{E}$.
\end{proof}

\begin{remark}
    If a symmetric composition algebra $\mathcal{S}$ is not an Okubo algebra, then its commutative center contains nonzero elements. Thus, it is possible that $w \in C_{\mathcal{S}}$ even if $w \neq 0$. Since the vertices of $\Gamma_C(\mathcal{S})$ are the elements of $\mathbb{P}(\mathcal{S}/C_\mathcal{S})$, in this case the chain of commutations $x \leftrightarrow w \leftrightarrow y$ does not correspond to any path in the graph $\Gamma_C(\mathcal S)$.
\end{remark}

\begin{theorem}
\label{theorem:quasi-idempotents-distance-two}
    Let $\Okubo$ be an Okubo algebra over an arbitrary field~$\F$, and let $x, y \in \mathcal E$. Then $\D([x],[y]) \leq 2$ in $\Gamma_C(\Okubo)$, and if $\D([x],[y]) = 2$, then one can choose $z \in \mathcal{E}$ such that $[x] \leftrightarrow [z] \leftrightarrow [y]$.
\end{theorem}

\begin{proof}
    Let $x*x = \lambda x$, $y*y = \mu y$. Set
    \[
    w = x*y + y*x - \mu x - \lambda y = (x+y)*(x+y) - (\lambda + \mu)(x+y).
    \]
    If $w \neq 0$, then, by Lemmas~\ref{lemma:length-two-path-quasi-idempotents} and~\ref{lemma:middle-element-quasi-idempotents}, $w \in \mathcal{E}$ and $[x]\leftrightarrow[w]\leftrightarrow[y]$ in $\Gamma_C(\Okubo)$.
    
    In what follows we assume that $w = 0$. Consider three cases:
    \begin{enumerate}
        \item If $\lambda \neq 0 \neq \mu$, then $e = x / \lambda$ and $f = y / \mu$ are nonzero idempotents. By Theorem~\ref{theorem:idempotents-distance-two} and Proposition~\ref{proposition:middle-element}, $\D([e], [f]) \leq 2$, and one can choose $z \in \mathcal{E}$ as the intermediate element.

        \item Let $\lambda = 0$ or $\mu = 0$, but not both. Without loss of generality we may assume that $\lambda = 0$. Set $f = y / \mu$, then
        \begin{align*}
            (f+x)*(f+x) &= f*f + x*f + f*x + x*x \\
            &= f + (x*y + y*x)/\mu = f + (w + \mu x)/\mu = f + x,
        \end{align*}
        that is, $f$ and $f + x$ are nonzero idempotents. By Theorem~\ref{theorem:idempotents-distance-two} and Proposition~\ref{proposition:middle-element}, there exists $0 \neq z \in C_\Okubo(f) \cap C_\Okubo(f + x) \cap \mathcal{E}$. But then $z$ also commutes with the element~$x$.

        \item If $\lambda = \mu = 0$, then the equality $w = 0$ means that $x*y = -y*x$. If $x*y = 0$, then $[x] \leftrightarrow [y]$; otherwise,
        \[
        x*(x*y) = -x*(y*x) = - \n(x)y = 0 = \n(x)y = (x*y)*x
        \]
        yields $[x] \leftrightarrow [x*y] \leftrightarrow [y]$. Moreover, by Eqs.~\eqref{equation:symmetric} and~\eqref{equation:lin-of-symm}, we have
        \begin{align*}
        (x*y)*(x*y) &= \n(x,x*y)y-((x*y)*y)*x \\
        &= \n(x*x,y)y + ((y*x)*y)*x \\
        &= \n(y)x*x = 0. \qedhere
        \end{align*}
    \end{enumerate}
\end{proof}

\begin{proposition}
\label{proposition:quasi-idempotents-is-comm-subalgebra}
    Let $\Okubo = \Okubo_{1, \beta}$ be a non-split Okubo algebra over a field~$\F$, $\chrs \F = 3$, see the multiplication table~\ref{table:okubo-algebra-isotropic}. Then $\mathcal E \cup \{ 0 \}$ is a three-dimensional commutative subalgebra. In particular, $\D([x], [y]) \leq 1$ for any $x, y \in \mathcal E$.
\end{proposition}

\begin{proof}
    Set $e = z_{1, 0} + z_{2, 0}$, $u = z_{0, 1} + z_{1, 1} + z_{2, 1}$, $v = z_{0, 2} + z_{1, 2} + z_{2, 2}$, and $\mathcal D = \spn\{ e, u, v \}$. Then Table~\ref{table:okubo-algebra-isotropic} implies that $\mathcal D$ is a three-dimensional commutative subalgebra with the multiplication table
    \begin{gather*}
    e*e = e, \quad e * u = u * e = -u, \quad e * v = v * e = -v,\\
    u*u = v*v = v*u = u*v = 0.
    \end{gather*}
    In particular, for any $d = d_1 e + d_2 u + d_3 v \in \mathcal D$ we have $d*d = d_1 d$, that is, $d \in \mathcal E \cup \{ 0 \}$. It remains to show that $\mathcal E \subseteq \mathcal D$.

    By Lemma~\ref{lemma:two-dim-comp-subalgebra-without-idempotents}, for each $x \in \mathcal{E}$ the polynomial $\chi_x$ is reducible over $\F$. Thus, $\mathcal{E} \subseteq \mathcal{L}$, where
    \[
    \mathcal L = \left\{ x \in \Okubo \mid \text{the polynomial } \chi_x \text{ is reducible over } \F \right\}.
    \]
    Since $\chrs \F = 3$, the polynomial $\chi_x(t) = t^3 - \scpr{x}{x*x}$ is reducible if and only if $\scpr{x}{x*x} \in \F^{\cdot 3}$, where $\F^{\cdot 3} = \{ \gamma^3 \mid \gamma \in \F \}$ is a subfield of~$\F$.
    
    Consider the decomposition $x = \sum_{i, j} x_{i, j} z_{i, j} \in \Okubo$ with respect to the basis elements~$z_{i,j}$, where $0 \leq i, j \leq 2$ and $(i,j) \neq (0,0)$.
    According to~\cite[p.~1113]{EP96}, the cubic form $g(x) = \scpr{x}{x*x}$ is additive and satisfies the equality $g(\alpha x) = \alpha^3g(x)$, $\alpha \in \F$, so $g(x) = \sum_{i, j} x_{i, j}^3 g(z_{i, j})$. Applying Eq.~\eqref{equation:scpr-of-basis} and the identity $(a + b)^3 = a^3 + b^3$, valid for $\chrs \F = 3$, we obtain
    \[
    \scpr{x}{x*x} = s_0(x)^3 + s_1(x)^3 \beta + s_2(x)^3 \beta^2,
    \]
    where $s_j(x) = \sum_{i} x_{i, j}$, $j \in \{ 0, 1, 2 \}$.

    Since $\Okubo$ is not split, we have $\beta \neq \gamma^3$ for any $\gamma \in \F$. Indeed, otherwise one can consider an isomorphism $\Okubo_{1,\beta} \to \Okubo_{1,1}$ such that $z_{i,j} \mapsto \gamma^j z_{i,j}$ for all $0 \leq i, j \leq 2$ and $(i, j) \neq (0,0)$. The polynomial $t^3 - \beta^3 \in \F^{\cdot 3}[t]$ is irreducible over $\F^{\cdot 3}$, hence it is the minimal polynomial of $\beta$. Therefore, the elements $1$, $\beta$, $\beta^2$ are linearly independent over~$\F^{\cdot 3}$, and then the condition $\scpr{x}{x*x} \in \F^{\cdot 3}$ is equivalent to $s_1(x) = s_2(x) = 0$.
    In this case $\scpr{x}{x*x} = s_0(x)^3$. Consequently, $\mathcal L$ is a vector subspace of dimension~$6$, and
    \[
    \mathcal L = \mathcal D \oplus \spn \{ w_0, w_1, w_2 \},
    \]
    where $w_0 = z_{1, 0}$, $w_1 = z_{0, 1} - z_{2, 1}$, $w_2 = z_{0, 2} - z_{1, 2}$. Indeed, all six vectors $e, u, v, w_0, w_1, w_2$ belong to $\mathcal L$ and are linearly independent, since the pairs $\{ e, w_0 \}$, $\{ u, w_1 \}$, and $\{ v, w_2 \}$, which belong respectively to the subspaces $\spn \{ z_{1, 0}, z_{2, 0} \}$, $\spn \{ z_{0, 1}, z_{1, 1}, z_{2, 1} \}$, and $\spn \{ z_{0, 2}, z_{1, 2}, z_{2, 2} \}$, are linearly independent.
    
     For $x, y \in \mathcal{L}$ consider the quadratic mapping and its associated bilinear mapping:
     \begin{gather*}
     \psi(x) = s_0(x) x + x*x,\\
     \psi(x, y) = \psi(x + y) - \psi(x) - \psi(y) = s_0(y) x + s_0(x) y + x*y + y*x.
     \end{gather*}
    Note that $\psi(x,d) = 0$ for any $x \in \mathcal L$ and $d \in \mathcal D$.
    Indeed, by linearity, this condition is equivalent to the three equalities
    \begin{align*}
    s_0(x) e + e*x + x*e &= x,\\
    s_0(x) u + u*x + x*u &= 0,\\
    s_0(x) v + v*x + x*v &= 0,
    \end{align*}
    and one can use Table~\ref{table:okubo-algebra-isotropic} to verify that each of them holds for all basis vectors of $\mathcal L$.
     Then $0 = \psi(d,d) = 2 \psi(d) = - \psi(d)$, whence
     \[     
     \psi(x + d) = \psi(x) + \psi(d) + \psi(x,d) = \psi(x).
     \]
    Therefore, writing an arbitrary $x \in \mathcal L$ in the form $x = \lambda_0 w_0 + \lambda_1 w_1 + \lambda_2 w_2 + d$, where $\lambda_0, \lambda_1, \lambda_2 \in \F$ and $d \in \mathcal D$, we obtain
     \[
     \psi(x) = \sum_k \lambda_k^2 \psi(w_k) + \sum_{k < l} \lambda_k \lambda_l \psi(w_k, w_l).
     \]
     Since $s_0(w_0) = 1$, $s_0(w_1) = s_0(w_2) = 0$, and $w_1 * w_0 = w_0 * w_2 = 0$, a direct computation using Table~\ref{table:okubo-algebra-isotropic} shows that
     \begin{align*}
         \psi(w_0) &= z_{1, 0} + z_{1, 0} * z_{1, 0} = e,\\
         \psi(w_1) &= w_1 * w_1 = v,\\
         \psi(w_2) &= w_2 * w_2 = \beta u, \\
         \psi(w_0, w_1) &= w_1 + w_0 * w_1 = (z_{0, 1} - z_{2, 1}) + (z_{0, 1} - z_{1, 1}) = -u, \\
         \psi(w_0, w_2) &= w_2 + w_2 * w_0 = (z_{0, 2} - z_{1, 2}) + (z_{2, 2} - z_{1, 2}) = v, \\
         \psi(w_1, w_2) &= w_1 * w_2 + w_2 * w_1 = \beta z_{2, 0} + \beta z_{1, 0} = \beta e.
     \end{align*}
     Consequently,
     \[
     \psi(x) = (\lambda_0^2 + \beta \lambda_1 \lambda_2)e + (\beta \lambda_2^2 - \lambda_0 \lambda_1)u + (\lambda_1^2 + \lambda_0 \lambda_2)v.
     \]

    Now let $x \in \mathcal E$ and $x*x = \lambda x$. By Proposition~\ref{proposition:quadratic-subalgebra}, $\n(x) = \lambda^2$, so
    \[
    \scpr{x}{x*x} = \lambda \scpr{x}{x} = 2 \lambda \n(x) = - \lambda^3 \in \F^{\cdot 3},
    \]
    that is, $x \in \mathcal L$ and $\lambda = -s_0(x)$. Therefore, $\psi(x) = 0$, which yields
    \[
    \lambda_0^2 + \beta \lambda_1 \lambda_2 = 0, \quad \beta \lambda_2^2 - \lambda_0 \lambda_1 = 0, \quad \lambda_1^2 + \lambda_0 \lambda_2 = 0,
    \]
    whence
    \[
    \lambda_0^3 = -\beta \lambda_0 \lambda_1 \lambda_2 = - \beta^2 \lambda_2^3, \quad \lambda_1^3 = - \lambda_0 \lambda_1 \lambda_2 = -\beta \lambda_2^3.
    \]
    If $\lambda_2 \neq 0$, then $\beta = (-\lambda_1 / \lambda_2)^3 \in \F^{\cdot 3}$, which contradicts the algebra~$\Okubo$ being non-split. Hence $\lambda_2 = 0$, which yields $\lambda_0 = \lambda_1 = 0$ and $x \in \mathcal D$.

    Thus, $\mathcal E \cup \{ 0 \} = \mathcal D$ is a three-dimensional commutative subalgebra. In particular, any $x, y \in \mathcal E$ commute, so $\D([x], [y]) \leq 1$.
\end{proof}

\section{Commuting graphs of Okubo algebras}
\label{section:commuting-graph}

In this section we describe the connected components of the commuting graph $\Gamma_C(\Okubo)$ of an Okubo algebra $\Okubo$ over an arbitrary field~$\F$ and compute their diameters. Section~\ref{section:two-dim-comp-subalgebras} yields the description of the connected components which contain the vertices corresponding to the elements~$x$ with the polynomial~$\chi_x$ being irreducible over~$\F$. They are complete subgraphs of $\Gamma_C(\Okubo)$, that is, cliques. Theorem~\ref{theorem:quasi-idempotents-distance-two} and Proposition~\ref{proposition:quasi-idempotents-is-comm-subalgebra} of Section~\ref{section:path-of-len-2-between-quasi-idempotents} allow us to obtain an upper bound for the diameter of the connected component formed by all the remaining vertices. Thus, it remains to present an example of a pair of vertices where this bound is attained.

It follows from Proposition~\ref{proposition:idempotent-existence} and Lemma~\ref{lemma:two-dim-comp-subalgebra-without-idempotents} that there exists a nonzero element~$x \in \Okubo$ such that the polynomial~$\chi_x$ is reducible over~$\F$ if and only if $\Okubo$ contains a nonzero idempotent. Therefore, in order to construct an example of a pair of vertices such that the distance between them is the largest possible, we can use Theorem~\ref{theorem:Okubo-algebra-with-idempotents} which completely describes Okubo algebras with idempotents. We consider the cases $\chrs \F \neq 3$ and $\chrs \F = 3$ separately; moreover, the split and non-split cases will differ in characteristic~$3$.

\begin{example}
\label{example:path-of-length-4}
    Let $\chrs \F \neq 3$, and let $\Okubo$ be an Okubo algebra which contains nonzero idempotents. Using Table~\ref{table:okubo-algebra-idempotents}, we define
    \[
    a = x_7, \qquad b = x_5 + x_7.
    \]
    Then
    \[
        a*a = - \beta \gamma x_1, \qquad b*b = -\gamma (x_0 + (\beta + 1) x_1 + x_2 + 2 x_3).
    \]
    From the relations~\eqref{equation:norm-of-Okubo-with-idempotents} we obtain $\n(a,a*a) = \n(b,b*b) = 0$, so the polynomials $\chi_a$ and~$\chi_b$ are reducible over~$\F$.
    
    Since $a, b \notin \mathcal E$, Proposition~\ref{proposition:dim-of-centralizer} implies that $\dim C_\Okubo(a) = \dim C_\Okubo(b) = 2$, hence $C_\Okubo(a) = \alg{a}$ and $C_\Okubo(b) = \alg{b}$. Since $C_\Okubo(a) \cap C_\Okubo(b) = \{ 0 \}$, we have $\D([a], [b]) \geq 3$. If $\D([a], [b]) = 3$, then there exist nonzero elements $u = s_1 a + s_2 a*a$ and $v = t_1 b + t_2 b*b$, where $s_1,s_2,t_1,t_2 \in \F$, such that $u*v = v*u$. A direct computation shows that
    \begin{align*}
    u*v - v*u = &-\gamma(s_1 t_1 + 3\beta\gamma s_2 t_2) x_2
                -2\beta\gamma(s_1 t_2 + s_2 t_1) x_4\\
                &- \beta\gamma (s_1 t_2 + s_2 t_1) x_5
                - 2\gamma s_1 t_2 x_6
                - \gamma s_1 t_2 x_7.
    \end{align*}
    Equating to zero, we obtain a system of equations
    \[
    \begin{cases}
        s_1 t_2 = 0, \\
        s_2 t_1 = 0, \\
        s_1 t_1 + 3 \beta \gamma s_2 t_2 = 0,
    \end{cases}
    \quad \Longleftrightarrow \quad
    \begin{pmatrix}
        0 & s_1\\
        s_2 & 0\\
        s_1 & 3 \beta \gamma s_2
    \end{pmatrix}
    \begin{pmatrix}
        t_1\\
        t_2
    \end{pmatrix}
    =
    \begin{pmatrix}
        0\\
        0\\
        0
    \end{pmatrix}.
    \]
    Since $\chrs \F \neq 3$ and $\beta \gamma \neq 0$, $u \neq 0$ implies $v = 0$, a contradiction. Hence $\D([a],[b]) \geq 4$.
\end{example}

\begin{example}
\label{example:path-of-length-4-charF-3}
    Let $\chrs \F = 3$, and let $\Okubo = \Okubo_{1,\beta}$. First suppose that $\Okubo$ is the split Okubo algebra. Using Table~\ref{table:okubo-algebra-isotropic} for $\alpha = \beta = 1$, we define $a = z_{1, 0}$ and $b = z_{0, 1}$. From the relations~\eqref{equation:scpr-of-basis} we obtain $\n(a) = \n(b) = 0$ and $\scpr{a}{a*a} = \scpr{b}{b*b} = 1$. Consequently, the polynomials $\chi_a(t) = \chi_b(t) = t^3 - 1$ are reducible and
    \[
    4 \n(a)^3 - \scpr{a}{a*a}^2 = 4 \n(b)^3 - \scpr{b}{b*b}^2 = -1,
    \]
    that is, $\alg{a}$ and $\alg{b}$ are composition subalgebras. By Proposition~\ref{proposition:centralizer-algx},
    \begin{align*}
    C_\Okubo(a) &= \alg{a} = \spn \{ z_{1, 0}, z_{2, 0} \},\\
    C_\Okubo(b) &= \alg{b} = \spn \{ z_{0, 1}, z_{0, 2} \},
    \end{align*}
    so $C_\Okubo(a) \cap C_\Okubo(b) = \{ 0 \}$ and $\D([a], [b]) \geq 3$. If $\D([a], [b]) = 3$, then there exist nonzero elements $u = s_1 z_{1, 0} + s_2 z_{2, 0}$ and $v = t_1 z_{0, 1} + t_2 z_{0, 2}$, where $s_1,s_2,t_1,t_2 \in \F$, such that $u *  v = v * u$. From Table~\ref{table:okubo-algebra-isotropic} we obtain
    \[
    u * v = - s_1 t_1 z_{1, 1} - s_2 t_2 z_{2, 2}, \quad v*u = - s_2 t_1 z_{2, 1} - s_1 t_2 z_{1, 2}.
    \]
    Then $u$ and $v$ commute if and only if the following equations hold:
    \[
    s_1 t_1 = s_2 t_2 = s_2 t_1 = s_1 t_2 = 0.
    \]
    Thus, either $u = 0$ or $v = 0$, a contradiction. Hence $\D([a], [b]) \geq 4$.

    Now let $\Okubo$ be non-split, that is, $\alpha = 1$ and $\beta \neq \gamma^3$ for any $\gamma \in \F$. Define $a = z_{1, 0}$ and $b = z_{0, 1} - z_{2, 1} + z_{0,2} - z_{1,2}$, then
    \[
    b*b = \beta (z_{1,0} + z_{2,0} + z_{0,1} + z_{1,1} + z_{2,1}) + (z_{0, 2} + z_{1, 2} + z_{2, 2}),
    \]
    $\n(a) = 0$, $\scpr{a}{a*a} = 1$, $\n(b) = 2\beta$, and $\scpr{b}{b*b} = 0$. Consequently, the polynomials $\chi_a(t) = t^3-1$ and $\chi_b(t) = t^3$ are reducible over~$\F$, and
    \[
    4 \n(a)^3 - \scpr{a}{a*a}^2 = -1, \quad 4 \n(b)^3 - \scpr{b}{b*b}^2 = -\beta^3,
    \]
    so the subalgebras $\alg{a}$ and $\alg{b}$ are composition subalgebras. Similarly we obtain that $C_\Okubo(a) = \alg{a} = \spn \{ z_{1, 0}, z_{2, 0} \}$ and $C_\Okubo(b) = \alg{b} = \spn\{b,b*b\}$. Since $C_\Okubo(a) \cap C_\Okubo(b) = \{ 0 \}$, we have $\D([a], [b]) \geq 3$.
\end{example}

\begin{theorem}
\label{theorem:main-Okubo}
    Let $\Okubo$ be an Okubo algebra over a field $\F$. Then the vertex sets of the connected components of the commuting graph $\Gamma_C(\Okubo)$ are as follows:
    \begin{enumerate}
        \item If $\Okubo$ contains a nonzero idempotent, then we consider the set
        \[
        V = \left\{ [x] \in \mathbb P(\Okubo) \mid \text{the polynomial } \chi_x \text{ is reducible over } \F \right\},
        \]
        where $\chi_x(t) = t^3 - 3 \n(x) t - \scpr{x}{x*x}$;

        \item If $x\in \Okubo$ is such that the polynomial $\chi_x$ is irreducible over $\F$, then we have the set
        \[
        V_x = \mathbb{P}(\alg{x}).
        \]
    \end{enumerate}

    The diameter of the connected component with the vertex set $V$ equals~$3$ if $\chrs \F = 3$ and $\Okubo$ is not split, and~$4$ otherwise. The set $V_x$ corresponds to a clique, that is, a complete subgraph of $\Gamma_C(\Okubo)$, and hence has diameter~$1$.
\end{theorem}

\begin{proof}
    If $x \in \Okubo$ and $\chi_x$ is irreducible over $\F$, then, by Lemma~\ref{lemma:irreducible-characteristic-polynomial-properties}, $C_{\Okubo}(y) = \alg{x}$ for any nonzero $y \in \alg{x}$. Consequently, the vertex set $\mathbb{P}(\alg{x})$ defines a connected component of $\Gamma_C(\Okubo)$, and any two of its vertices are adjacent.

    Let $[x], [y] \in V$. By Lemma~\ref{lemma:two-dim-comp-subalgebra-without-idempotents},
    there exist elements $x' \in \mathcal E \cap \alg{x}$ and $y' \in \mathcal E \cap \alg{y}$, that is, $[x] \leftrightarrow [x']$ and $[y'] \leftrightarrow [y]$. By Theorem~\ref{theorem:quasi-idempotents-distance-two}, $\D([x'], [y']) \leq 2$, so $\D([x], [y]) \leq 4$.
    Moreover, if $\chrs \F = 3$ and $\Okubo$ is a non-split Okubo algebra, then, by Proposition~\ref{proposition:quasi-idempotents-is-comm-subalgebra}, $\D([x'], [y']) \leq 1$, whence $\D([x], [y]) \leq 3$.
    On the other hand, Examples~\ref{example:path-of-length-4} and~\ref{example:path-of-length-4-charF-3} demonstrate that the bounds on the diameters are sharp.
    Hence $V$ is a connected component whose diameter equals~$3$ if $\chrs \F = 3$ and $\Okubo$ is not split, and~$4$ otherwise. It remains to note that $V$ is nonempty if and only if $\Okubo$ contains a nonzero idempotent, see Proposition~\ref{proposition:idempotent-existence} and Lemma~\ref{lemma:two-dim-comp-subalgebra-without-idempotents}.
\end{proof}

\begin{remark} \label{remark:connectivity}
If $\chrs \F = 3$, then $\chi_x$ is irreducible if and only if $\scpr{x}{x*x} \neq \gamma^3$ for any $\gamma \in \F$. An element $x \in \Okubo$ with this property exists exactly when $\Okubo$ is a non-split Okubo algebra, see~\cite[Theorem~5.1]{Eld97}. Thus, $\Gamma_C(\Okubo)$ is connected if and only if $\Okubo$ is the split Okubo algebra.

If $\chrs \F \neq 3$, then a necessary condition for clique components to exist is the existence of separable cubic extensions of the field $\F$.
Indeed, by Theorem~\ref{theorem:main-Okubo}, each clique component is defined by an element $x \in \Okubo$ such that $\chi_x$ is irreducible. It follows from Lemma~\ref{lemma:irreducible-characteristic-polynomial-properties} that $\alg{x}$ is a two-dimensional composition algebra which is not a para-Hurwitz algebra, so it satisfies the condition of Theorem~\ref{theorem:classification-of-para-Hurwitz-algebras}(2). Such an algebra is uniquely determined by a cubic étale algebra $L$ over~$\F$ which is a field, see~\cite[(34.28)]{KMRT98}, and hence, by~\cite[(18.3)]{KMRT98}, $L$ is a separable extension of the field~$\F$ of degree~$3$. For example, the field $\F = \R$ or any real closed field admits no such extension, and consequently the graph $\Gamma_C(\Okubo)$ is connected.
\end{remark}

\section{Commuting graphs of Hurwitz and para-Hurwitz algebras}
\label{section:Hurwitz-graphs}

For the sake of completeness, we describe the connected components of the commuting graph of an arbitrary finite-dimensional flexible composition algebra $\mathcal{A}$, relying on the classification from Theorems~\ref{theorem:flexible-composition-classification} and~\ref{theorem:symmetric-composition-classification}. The case when $\mathcal{A}$ is an Okubo algebra was considered in the previous section, so we assume that $\mathcal{A}$ is either a Hurwitz algebra or a form of a para-Hurwitz algebra.

If $\dim \mathcal A \leq 2$, then, by Theorems~\ref{theorem:classification} and~\ref{theorem:classification-of-para-Hurwitz-algebras},
$\mathcal A$ is commutative, and hence the commuting graph $\Gamma_C(\mathcal A)$ has no vertices. By Theorem~\ref{theorem:classification-of-para-Hurwitz-algebras}, for $\dim \mathcal A > 2$ the forms of para-Hurwitz algebras are again para-Hurwitz algebras, so it remains to consider Hurwitz and para-Hurwitz algebras of dimensions $4$ and~$8$.

\begin{remark}
\label{remark:comm-graphs-of-Hurwitz-and-para-Hurwitz}
    Let $(\mathcal C, \cdot, \n)$ be a Hurwitz algebra over an arbitrary field~$\F$, and let $(\mathcal C, *, \n)$ be the corresponding para-Hurwitz algebra.
    Using Eq.~\eqref{equation:para-Hurwitz-multiplication}, one can directly verify that two elements $x, y \in \mathcal C$ commute under the multiplication~``$\cdot$'' if and only if they commute under~``$*$''. Consequently, the algebras $(\mathcal C, \cdot, \n)$ and $(\mathcal C, *, \n)$ have the same commutative center and the same commuting graph.
\end{remark}

Thus, it suffices to consider the case of a Hurwitz algebra of dimension $4$ or $8$. It is widely known (see, for example, \cite[p.~41, Chapter~2, Theorem~5]{Zhevlakov})
that $C_{(\mathcal{C},\cdot,\n)} = \F$ for $\dim \mathcal{C} \geq 4$. Therefore, by Definition~\ref{definition:graphs}, the vertex set of $\Gamma_C(\mathcal C)$ is $\mathbb{P}(\mathcal{C}/\F)$, that is, each vertex has the form $[x] = \F + \F x$ for some $x \in \mathcal{C} \setminus \F$.

Next, we show that if $\dim \mathcal{C} = 4$, i.e., $\mathcal{C}$ is a generalized quaternion algebra, then the graph $\Gamma_C(\mathcal{C})$ has no edges.

\begin{proposition}
\label{proposition:main-four-dim}
    Let $\dim \mathcal C = 4$. Then the graph $\Gamma_C(\mathcal C)$ has no edges, that is, each of its connected components consists of a single vertex, which has the form $[x] = \F + \F x$ for some $x \in \mathcal{C} \setminus \F$.
\end{proposition}

\begin{proof}
    This follows immediately from the widely known equality
    \[
    C_{(\mathcal C, \cdot, \n)}(x) = \F[x] = \F + \F x,
    \]
    which holds for any $x \in \mathcal{C} \setminus \F$. One way to prove it is as follows: consider the Hurwitz algebra $\mathcal{C}_{\overline{\F}} = \mathcal{C} \otimes_{\F} \overline{\F}$ over the field $\overline{\F}$. It is split, and hence isomorphic to $M_2(\overline{\F})$, the algebra of $2 \times 2$ matrices over the field $\overline{\F}$, see~\cite[p.~46, Chapter~2, Theorem~7]{Zhevlakov}. Any nonscalar matrix $x \in M_2(\overline{\F})$ is nonderogatory, so $C_{M_2(\overline{\F})}(x) = \overline{\F}[x]$, see Theorem~\ref{theorem:commutation-of-nonderogatory-matrix}. The dimension of the centralizer does not change under the field extension, and $\F[x] \subseteq C_{(\mathcal C, \cdot, \n)}(x)$, whence the required equality follows.
\end{proof}

It remains to consider the case $\dim \mathcal C = 8$. Lemma~\ref{lemma:centralizer-in-Hurwitz-algebra} below shows that one can also obtain the explicit form of the centralizer for any element of a generalized octonion algebra. To describe it, we need the following definition.

\begin{definition}
    Let $\A$ be an arbitrary algebra. The {\em orthogonalizer} of an element $a \in \A$ is the set of elements in $\A$ which are orthogonal to $a$:
    \[
    O_\A(a)=\big\{ b \in \A \mid  ab=ba=0 \big\}.
    \]
    The {\em orthogonality graph} $\Gamma_O(\A)$ is a graph whose vertex set is $\mathbb{P}(Z_{LR}(\A))$, where $Z_{LR}(\A)$ is the set of two-sided zero divisors in $\A$, and two distinct vertices $\langle a \rangle = \F a$ and $\langle b \rangle = \F b$ are adjacent if and only if $ab=ba=0$.
\end{definition}

Note that if $\A$ is a finite-dimensional composition algebra, then, by Proposition~\ref{proposition:norm-of-zero-divisor}, the set $Z_{LR}(\A)$ of two-sided zero divisors coincides with the set $Z(\A)$ of all zero divisors in $\A$, which consists exactly of all nonzero isotropic elements.

\begin{notation}
    Consider any subset $X \subset (\mathcal C, \cdot, \n)$. The set of elements which are orthogonal to all elements~$x \in X$ with respect to the symmetric bilinear form $\n(\cdot,\cdot)$ is denoted by \[ X^\perp = \{ a \in \mathcal{C} \mid \n(x,a) = 0 \text{ for all } x \in X \}. \]
\end{notation}

\begin{lemma}
\label{lemma:centralizer-in-Hurwitz-algebra}
    Let $\dim \mathcal{C} = 8$ and $x \in \mathcal C \setminus \F 1$.
    \begin{enumerate}
        \item If $\chrs \F \neq 2$, then
        \[
        C_{(\mathcal C, \cdot, \n)}(x) = 
        \begin{cases}
            \F \oplus \F x, & \dis(x) \neq 0, \\
            \F \oplus O_{(\mathcal C, \cdot, \n)}(x - \overline x), & \dis(x) = 0,
        \end{cases}
        \]
        where $\dis(x) = \t(x)^2 - 4\n(x)$, see Notation~\ref{notation:discriminant}. The dimension of $C_{(\mathcal C, \cdot, \n)}(x)$ equals~$2$ in the first case and $4$ in the second.
        \item If $\chrs \F = 2$, then
        \[
        C_{(\mathcal C, \cdot, \n)}(x) = 
        \begin{cases}
            \F \oplus \F x, & \t(x) \neq 0, \\
            \{ 1, x \}^\perp, & \t(x) = 0.
        \end{cases}
        \]
        The dimension of $C_{(\mathcal C, \cdot, \n)}(x)$ equals $2$ in the first case and $6$ in the second.
    \end{enumerate}
\end{lemma}

\begin{proof}
    Note that
    \[
    \n(x - \overline{x}) = \n(2x-\t(x)1) = 4\n(x) + \t(x)^2 - 2\t(x)\n(x,1) = 4\n(x) - \t(x)^2 = -\dis(x).
    \]
    Then the required statement follows immediately from \cite[Lemma~3.1 and Corollary~3.3]{Knarr-Stroppel-25} and~\cite[Lemma 2.20]{Zhilina}.
\end{proof}

The statements 3.3--3.6 of~\cite{Zhilina-Pavlinov-ortho} consider paths in the orthogonality graph $\Gamma_O(\Okubo)$ of an arbitrary Okubo algebra $\Okubo$ which connect vertices $x$ and $y$ with $x*x = y*y = 0$. The proofs of these statements are valid verbatim for an arbitrary symmetric composition algebra $(\mathcal{S},*,\n)$, $\dim \mathcal{S} = 8$. Indeed, the underlying description of annihilators and their intersections, see the paper by Matzri and Vishne \cite[Theorem~3.1, Propositions~3.4 and~3.8]{Matzri}, was originally obtained precisely for symmetric composition algebras of dimension~$8$.

\begin{lemma}[{\cite[Corollary 3.5]{Zhilina-Pavlinov-ortho}}] \label{corollary:distance-at-most-two}
    Let $x, y \in Z(\mathcal{S})$ be such that $x*x = y*y = 0$. Then $\D(\langle x \rangle,\langle y \rangle) \leq 2$ in $\Gamma_O(\mathcal{S})$ if and only if $\n(x,y) = 0$.
\end{lemma}

It follows from Eq.~\eqref{equation:para-Hurwitz-multiplication} that for any element $x \in \mathcal{C}$ we have $O_{(\mathcal{C},\cdot,\n)}(x) = O_{(\mathcal{C},*,\n)}(x)$, that is, its orthogonalizers in a Hurwitz algebra and in the corresponding para-Hurwitz algebra coincide. Since Lemma~\ref{corollary:distance-at-most-two} can be applied to the para-Hurwitz algebra $\mathcal{S} = (\mathcal{C},*,\n)$, $\dim \mathcal{C} = 8$, its result is valid for the Hurwitz algebra~$(\mathcal{C}, \cdot, \n)$ as well.

\begin{remark} \label{remark:Hurwitz-orthogonality}
    If $a \in \mathcal C \setminus \{ 0 \}$ and $a\cdot a = 0$, then Eq.~\eqref{equation:ch} yields $\t(a) = \n(a) = 0$.
    Moreover, for any $b \in O_{(\mathcal C, \cdot, \n)}(a)$ we have $a \cdot b = 0$ and $a \cdot \overline{b}=- \overline{a} \cdot \overline{b}= -\overline{b \cdot a}=0$, whence $\t(b) = \n(b) = 0$, and consequently $b \cdot b = 0$.
\end{remark}

\begin{lemma}
\label{lemma:dist-between-degenerate-elem}
    Let $\dim \mathcal C = 8$, and let $x, y \in \mathcal C \setminus \{ 0 \}$ be such that $x\cdot x = y \cdot y = 0$. Then in the orthogonality graph $\Gamma_O(\mathcal{C})$ we have
    \[
    \D(\langle x \rangle, \langle y \rangle) =
    \begin{cases}
        0, & y \in \F x, \\
        1, & x \cdot y = 0 \text{ and } y \notin \F x, \\
        2, & \scpr{x}{y} = 0 \text{ and } x \cdot y \neq 0, \\
        3, & \scpr{x}{y} \neq 0.
    \end{cases}
    \]
\end{lemma}

\begin{proof}
    Let $d = \D(\langle x \rangle, \langle y \rangle)$. The case $d = 0$ means that $\langle x \rangle = \langle y \rangle$, that is, $y \in \F x$.
    
    The vertices $\langle x \rangle$ and $\langle y \rangle$ are adjacent in $\Gamma_O(\mathcal{C})$ if and only if $y \notin \F x$ and $y \in O_{(\mathcal C, \cdot, \n)}(x)$. By Remark~\ref{remark:Hurwitz-orthogonality}, $\t(x) = \t(y) = 0$, so the conditions $x \cdot y = 0$ and $y \cdot x = \overline{y} \cdot \overline{x} = \overline{x \cdot y} = 0$ are equivalent. This gives the case $d = 1$.
    
    The equality $\scpr{x}{y} = 0$ is equivalent to $d \leq 2$ by Lemma~\ref{corollary:distance-at-most-two}. Together with the previous two cases, this means that $d = 2$ is equivalent to $\scpr{x}{y} = 0$, $x \cdot y \neq 0$.

    If $\scpr{x}{y} \neq 0$, then $d \geq 3$. Let us show that $d \leq 3$. Since $\dim O_{(\mathcal C, \cdot, \n)}(y) = 3$, there exists a nonzero $z \in x^\perp \cap O_{(\mathcal C, \cdot, \n)}(y)$. By Remark~\ref{remark:Hurwitz-orthogonality}, we have $z \cdot z = 0$, so Lemma~\ref{corollary:distance-at-most-two} implies that $\D(\langle x \rangle, \langle z \rangle) \leq 2$. Hence $d = 3$.
\end{proof}

\begin{proposition} \label{proposition:equal-distance}
    Let $\chrs \F \neq 2$, $\dim \mathcal C = 8$, and let the elements $x, y \in \mathcal C \setminus \{ 0 \}$ be such that $x\cdot x = y \cdot y = 0$. Then the distance between the vertices $[x]$ and $[y]$ in $\Gamma_C(\mathcal{C})$ coincides with the distance between the vertices $\langle x \rangle$ and $\langle y \rangle$ in $\Gamma_O(\mathcal{C})$, that is,
    \[
    \D_{\Gamma_C(\mathcal{C})}([x],[y]) = \D_{\Gamma_O(\mathcal{C})}(\langle x \rangle,\langle y \rangle).
    \]
\end{proposition}

\begin{proof}
    If two elements are orthogonal, then they commute, so any path between $\langle x \rangle$ and~$\langle y \rangle$ in $\Gamma_O(\mathcal{C})$ induces a path between $[x]$ and $[y]$ in $\Gamma_C(\mathcal{C})$ of the same length. Consequently, $\D_{\Gamma_C(\mathcal{C})}([x],[y]) \leq \D_{\Gamma_O(\mathcal{C})}(\langle x \rangle,\langle y \rangle)$.

    We prove the reverse inequality. By Remark~\ref{remark:Hurwitz-orthogonality}, we have $\t(x) = \n(x) = 0$, so $\dis(x) = 0$ and, by Lemma~\ref{lemma:centralizer-in-Hurwitz-algebra}(1), $C_{(\mathcal C, \cdot, \n)}(x) = \F \oplus O_{(\mathcal C, \cdot, \n)}(x -\overline x) = \F \oplus O_{(\mathcal C, \cdot, \n)}(x)$. For an arbitrary $z \in C_{(\mathcal C, \cdot, \n)}(x)$, $z \notin \F 1$, consider $z' = z - \overline{z} \neq 0$; then $[z'] = [z]$ and $\t(z') = 0$.
    Since $\t(w) = 0$ for any $w \in O_{(\mathcal C, \cdot, \n)}(x)$, we obtain $z' \in O_{(\mathcal C, \cdot, \n)}(x)$. By Remark~\ref{remark:Hurwitz-orthogonality}, $\n(z') = 0$ and $z' \cdot z' = 0$. Therefore, any path in $\Gamma_C(\mathcal{C})$ of the form
    \[
    [x] \leftrightarrow [z_1] \leftrightarrow \ldots \leftrightarrow [z_k] \leftrightarrow [y]
    \]
    induces the following path in $\Gamma_O(\mathcal{C})$:
    \[
    \langle x \rangle - \langle z'_1 \rangle - \ldots - \langle z'_k \rangle - \langle y \rangle. \qedhere
    \]
\end{proof}

\begin{theorem}
\label{theorem:main-hurwitz}
    Let $(\mathcal C, \cdot, \n)$ be a Hurwitz algebra of dimension~$8$ over an arbitrary field~$\F$, and let $\mathcal S = (\mathcal C, *, \n)$ be the corresponding para-Hurwitz algebra. Then the graphs $\Gamma_C(\mathcal C)$ and $\Gamma_C(\mathcal S)$ coincide and are disconnected, and the vertex sets of their connected components are as follows:
    \begin{enumerate}
        \item The set
        \[
        V = \{ [x] = \F + \F x \mid x \in \mathcal C \setminus \F 1, \; \dis(x) = 0 \}
        \]
        whenever it is nonempty;
        \item The set
        \[
        V_x = \{ [x] = \F + \F x \}
        \]
        for each $x \in \mathcal C \setminus \F 1$ that satisfies the condition $\dis(x) \neq 0$.
    \end{enumerate}
    If $\chrs \F = 2$, then the condition $\dis(x) = \t(x)^2 - 4\n(x) = 0$ is equivalent to $\t(x) = 0$, and the set $V$ defines a connected component of diameter~$2$. If $\chrs \F \neq 2$, then $V$ is nonempty if and only if $(\mathcal{C}, \cdot, \n)$ is the split octonion algebra. In this case, the diameter of the connected component with the vertex set~$V$ equals~$3$. Each $V_x$ corresponds to an isolated vertex of the graph.
\end{theorem}

\begin{proof}
    Let $x \in \mathcal C \setminus \F 1$. If $\chrs \F \neq 2$, then, by Lemma~\ref{lemma:centralizer-in-Hurwitz-algebra}(1), for $\dis(x) \neq 0$ the vertex $[x]$ is isolated, and for $\dis(x) = 0$ we have $[x] = [x']$, where $x' = x - \overline{x}$. Since $\t(x') = \n(x') = 0$, Eq.~\eqref{equation:ch} yields $x' \cdot x' = 0$. It follows from Lemma~\ref{lemma:dist-between-degenerate-elem} and Proposition~\ref{proposition:equal-distance} that if $V$ is nonempty, then it defines a connected component of diameter at most $3$. The existence of a nonzero isotropic element means that the Hurwitz algebra $(\mathcal{C},\cdot,\n)$ is split, and hence it is isomorphic to the Zorn vector-matrix algebra, see Example~\ref{example:Zorn-algebra}. As an example of vertices at distance $3$ from each other, one can take the elements
    \[
    x = \begin{pmatrix}
        0 & (1,0,0)\\
        (0,0,0) & 0
    \end{pmatrix}
    \quad \text{and} \quad
    y = \begin{pmatrix}
        0 & (0,0,0)\\
        (1,0,0) & 0
    \end{pmatrix}.
    \]
    Then $x \cdot x = y \cdot y = 0$ and $\n(x,y) = -1$.

    If $\chrs \F = 2$, then, by Lemma~\ref{lemma:centralizer-in-Hurwitz-algebra}(2), any vertex $[x]$ with $\t(x) \neq 0$ is isolated, while traceless vertices form a connected component where adjacency is given by the condition $\scpr{x}{y} = 0$. It can be easily seen that the diameter of such a component equals two.
\end{proof}

\medskip

The authors are grateful to Professor A. E. Guterman for careful attention to this work and valuable discussions.

\bibliographystyle{abbrvurl}
\bibliography{bibfile-arXiv}

\end{document}